\documentclass[11pt]{article}
\usepackage{amssymb}
\usepackage{amsfonts}
\usepackage{amsmath}

\newtheorem{theorem}{Theorem}

\newtheorem{corollary}[theorem]{Corollary}
\newtheorem{definition}[theorem]{Definition}

\newtheorem{proposition}[theorem]{Proposition}

\newenvironment{proof}[1][Proof]{\noindent\textbf{#1.} }{\ \rule{0.5em}{0.5em}}

\newcommand{\BibTeX}{{\rm B\kern-.05em{\sc
          i\kern-.025emb}\kern-.08em\TeX}}

\newtheorem{theo}{Theorem}[section]
\newtheorem{lem}[theo]{Lemma}

\newcommand\ee{\end{equation}}
\newcommand\bes{\begin{eqnarray}}
\newcommand\ees{\end{eqnarray}}
\newcommand\bess{\begin{eqnarray*}}
\newcommand\eess{\end{eqnarray*}}

\numberwithin{equation}{section}
\begin{document}
\title{ Bounded Variation Solutions and its Spatiotemporal Regularity of the Dilatant MHD Boundary Layer Equation}
\date{}
\author{Huashui Zhan\thanks{Corresponding author: 2012111007@xmut.edu.cn (H. Zhan)}
\\
{\footnotesize {School of Mathematics and Statistics, Xiamen University of
Technology, Xiamen, Fujian 361024, China}}}

\maketitle

\begin{abstract} The well-posedness theory for a kind of ultra-parabolic equation is established and the geometry of the discontinuity set is explored. Through a discretization approach, the local analytic solvability for the dilatant MHD boundary layer system is studied. Based on these, by the Crocco transformation, the dilatant MHD boundary layer system is transformed to a degenerate parabolic equation with a nonlinear boundary value condition. A new variable transformation further converts the dilatant MHD boundary layer equation into an ultra-parabolic equation. Then the stability of entropy solutions for this ultra-parabolic equation can be persisted even without any boundary value condition. Moreover, the spatiotemporal regularity is discussed by the BV analytic method, providing a new perspectives for research in this field.
\end{abstract}

\section{Introduction}

\subsection{Boundary layer with Newtonian fluids types}

Within the theoretical framework of Newtonian viscous fluid dynamics, a linear relationship is established between tangential stress components and the corresponding shear deformation rates, which serves as the core physical basis for the formulation of the Navier-Stokes system. As a widely recognized outstanding problem in mathematical fluid mechanics, the global existence and regularity of solutions to the three-dimensional incompressible Navier-Stokes equations remains one of the seven Clay Mathematics Institute Millennium Prize Challenges  \cite{F} (It is reported that Open AI has solved this problem recently).
The well-posedness analysis of the Prandtl boundary layer equations has gradually become a central research topic in boundary layer theory, since this system directly arises from the zero-viscosity asymptotic limit of the Navier-Stokes equations under no-slip boundary constraints. A substantial body of rigorous mathematical results on this topic has been accumulated over the past decade, covering issues ranging from local-in-time well-posedness under monotonicity conditions to the finite-time blowup mechanism of classical solutions; comprehensive surveys of these developments can be found in the cited works \cite{AWXY, LYZ, LWY, WWZ, XZ,Zhang,zz} and the extensive reference lists contained therein.
In parallel research lines, the magnetohydrodynamic boundary layer system, which characterizes the near-wall motion of electrically conducting viscous fluids under externally applied magnetic fields, has also developed into an active research direction. Its theoretical value is further supported by a broad range of practical application backgrounds, spanning aerospace engineering, geophysical dynamo theory, metallurgical industrial processing and other related fields. Systematic introductions to the fundamental structure, typical solution properties and recent advances of this class of equations can be found in the monograph \cite[Chapter 9]{pa38} of the specified reference, alongside the subsequent series of studies published from 2021 to 2024 and the related literature cited in those works \cite{DJL2021, GLY2024, WZ2024}.

\subsection{Boundary layer with non-Newtonian fluids types}

But, the Newtonian model fails to accurately describe many common media, such as melted polymers, suspensions, emulsions, and dye-stuffs. The non-Newtonian fluids exactly exhibit shear-rate-dependent viscosity and are classified as shear-thinning, shear-thickening, or generalized Newtonian fluids \cite{EL}. Various models have been developed to describe such flows as melted polymers, suspensions, emulsions, and dye-stuffs, among which the Ostwald model for nonlinear viscous fluids relates the stress tensor components to powers of the deformation velocity tensor components, one can refer to \cite{pa38} for more details.

This has spurred research into non-Newtonian MHD boundary layers, where the fluid viscosity depends on the shear rate. Recent studies have made notable advances in understanding both Newtonian and non-Newtonian MHD flows, employing a combination of advanced numerical techniques and analytical models, research has intensified to address the existence, uniqueness, and stability of solutions for the boundary layers under magnetic effects \cite{AWXY,LX,LZ,Ma,TW,VK}. However, since the Lorentz force introduces additional nonlinearity, complicating a priori estimates, that magnetic fields alter energy dissipation mechanisms leads to the anisotropic dissipation, there are few references on the global solution for the non-Newtonian MHD boundary layer system can be founded. The most important progress was made by Jiang-Jiang \cite{JJ}, they investigated the global existence and asymptotic behavior of classical solutions to the three-dimensional (3D) incompressible non-resistive viscous magnetohydrodynamic (MHD) equations with large initial perturbations in a 3D periodic domain. The key focus is on understanding how a strong impressed magnetic field can prevent the singularity formation of these solutions.

In this paper, we consider the non-Newtonian MHD boundary layer system in the plane-parallel domain $D=\{0<x<X, 0<y<\infty\}$, which has the form
\begin{equation}\label{eq1.1}
\left\{\begin{array}{ll}
\frac{\partial u}{\partial t}+u\frac{\partial u}{\partial x}+v\frac{\partial u}{\partial y}=-\frac{1}{\rho}\frac{\partial p}{\partial x}+\nu \frac{\partial}{\partial y}\left(|u_{y}|^{n-1}u_{y}\right)+d^2(U-u)               \mbox{,}\\
\frac{\partial u}{\partial x}+\frac{\partial v}{\partial y}=0,
\end{array}\right.
\end{equation}
where $p$ is the pressure, $\nu$ is the kinematic viscosity, $d^2(x)=\frac{\sigma B^2(x)}{\rho}$ in which ${B}$ is the effect of the magnetic field, $\eta$ is the magnetic diffusivity, $\rho$ is the charge density, $\sigma$ is the conductivity of the material.  The initial-boundary value condition matching up with (\ref{eq1.1}) has the form
\begin{equation}\label{eq1.2}
\left\{\begin{array}{ll}
u(x,y,0)=u_{0}(x,y),\quad u(0,y,t)=u_{1}(y,t){,}\\
   u(x,0,t)=0,\ v(x,0,t)=v_{0}(x,t){,}\\
 \lim\limits_{y \to \infty} u(x,y,t)=U(x,t){.}
\end{array}\right.
\end{equation}
Here, $U(t,x)$ is the velocity at the outer edge of the boundary layer, which satisfies
$$
 U_{t}+UU_{x}=-\frac{1}{\rho}\frac{\partial p}{\partial x}-\sigma EB -\sigma B^2U.
 $$
and it is assumed that $u_{0}>0$ for $y>0$,
 $$
U(t,0)=0,\ U(t,x)>0,\ x>0.
$$

In (\ref{eq1.1})-(\ref{eq1.2}), the case $n=1$ corresponds to the usual MHD boundary layer system, the case $0<n<1$ has been proposed as being descriptive of the pseudo-plastic MHD boundary layer system and $n>1$ describes the dilatant MHD boundary layer system.

For the pseudo-plastic MHD boundary layer system (i.e., $0<n<1$), Ole\v{i}nik-Samokhin \cite[Chapter 8]{pa38} introduced a kind of the Crocco transformation
transformed (\ref{eq1.1})-(\ref{eq1.2}) to a degenerate parabolic equation with a nonlinear boundary value condition.
Under some restrictions, Ole\v{i}nik-Samokhin \cite[Chapter 9]{pa38} had shown that there is a global analytic solution to equation (\ref{eq1.3}) with $X$ depending on $W,V,v_1, w_0, n,\nu, m$, and one also may be able to obtain the existence of a local analytic solution for any given $X>0$.

However, there are fewer important results in the dilatant case (i.e., $n>1$) compared with the pseudo-plastic case. Though Ole\v{i}nik-Samokhin \cite[Chapter 7]{pa38} has discussed the boundary layer theory of non-Newtonian fluids both in the pseudo-plastic case and in the dilatant case, and the following chapter Ole\v{i}nik-Samokhin \cite[Chapter 8]{pa38} has discussed the pseudo-plastic MHD boundary layer system we have said above, the dilatant MHD boundary layer system ($n>1$) has not appeared in Ole\v{i}nik-Samokhin \cite[Chapter 8]{pa38}. Moreover, According to the author's incomplete statistics, the relevant references are very difficult to find. This is one of the main reasons we choose the dilatant MHD boundary layer system ($n>1$) to be considered in what follows.

\subsection{The dilatant fluids MHD boundary layer equation}

 Employing an extended Crocco-type transformation adapted for dilatant MHD flows
\begin{equation}\label{eq1.03}
\tau=t,\quad\xi=x,\quad\eta=\frac{u(x,y,t)}{U(x,t)},
\end{equation}
we introduce a new variable matching up with the dilatant MHD boundary layer system as following
$$
w(\xi,\eta,\tau)=\frac{|u_{y}|^{n-1}u_{y}(x,y,t)}{U^{\frac{2n}{n+1}}},\ (\xi,\eta,\tau)\in\Omega=\{\ 0<\xi<X,\ 0<\eta<1, 0<\tau<T\}
$$
by a similar method (but more complicate), which focus on the boundary layer of the dilatant non-Newtonian fluids in Ole\v{i}nik-Samokhin \cite[Chapter 7]{pa38}, we can transform the non-Newtonian dilatant MHD boundary layer system (\ref{eq1.1})-(\ref{eq1.2}) to
\begin{equation}\label{eq1.3}
n\nu |w|^2w^{\frac{1-n}{n}}w_{\eta\eta}-w_{\tau}-\eta Uw_{\xi}+Aw_{\eta}+B_1w=0,  (\xi,\eta,\tau)\in\Omega.
\end{equation}
Here and the after, we use the denotations
$$
A=(\eta^2-1)U_{x}+(\eta-1)\frac{U_t}{U},\  B_1=-\frac{2n}{n+1}\left(\eta U_{x}+\frac{U_t}{U}\right)-nd^2U^{\frac{2n}{n+1}}.
$$
For the convenience, we can call Equation (\ref{eq1.3}) as the dilatant MHD boundary layer equation.
The initial and the boundary value conditions for Equation (\ref{eq1.3}) are
\begin{equation}\label{eq1.4}
w|_{\tau=0}=\frac{|u_{0y}|^{n-1}u_{0y}}{U^{\frac{2n}{n+1}}(0,x)}=w_0(\xi,\eta),
\end{equation}
\begin{equation}\label{eq1.41}
 w(0,\eta,\tau)=\frac{|u_{1y}|^{n-1}u_{1y}}{U(t,0)}=w_1(\eta,\tau),\
w|_{\eta =1}=0,\  (\nu |w|^{\frac{1-n}{n}}ww_{\eta}-U^{\frac{1-n}{n+1}}v_0|w|^{\frac{1-n}{n}}w+C)|_{\eta=0}=0,
\end{equation}
where
$$
C=U_x+\frac{U_t}{U}.
$$
Compared with the pseudo-plastic case, some evidences suggest that maybe it is more difficult to study the well-posedness problem of the dilatant MHD boundary layer system  (\ref{eq1.1})-(\ref{eq1.2}). We first noticed that Ole\v{i}nik-Samokhin \cite[Chapter 8]{pa38} only considers the stationary case of the dilatant MHD boundary layer system and shows the existence of the local analytic solutions by the Von Mises transformation, the content does not involve any related information about studying local analytical solutions for unsteady cases through the Crocco transformation. Secondly, in \cite{zhang}, the global existence of weak solution to the pseudo-plastic non-Newtoinan fluids boundary layer system is proved, while, there is only a local weak solution for the dilatant non-Newtoinan fluids boundary layer system is obtained. Moreover, there are few papers on the global solutions for the dilatant MHD boundary layer system  (\ref{eq1.1})-(\ref{eq1.2}) could be found.

To fill the gap in this area, in our paper, we first draw on relevant experience of the Prandtl system in \cite[Chapter 4]{pa38} to show that there is a local analytic solution of the dilatant MHD boundary layer system (\ref{eq1.1})-(\ref{eq1.2}) with the Oleinik assumption
\begin{equation}\label{eq9.100}
C_0^{-1}(1-\eta)^{n}\leq w_0(\xi, \eta)\leq C_0(1-\eta)^{n}.
\end{equation}
 Here, the local solution means that $T$, the upper boundedness of time variable $t$, depends on $u_0, v_0, u_1$ and $U$.  Without loss of generality, we may assume that $w\geq0$ (if it's not the case, we just pay attention to $|w|=(w^2)^{\frac{1}{2}}$ when calculating the partial derivatives). By the Crocco inverse transformation,  we can prove that there is a local analytic solutions for the dilatant MHD boundary layer system (\ref{eq1.1})-(\ref{eq1.2}). This conclusion supplements and improves upon the relevant research work in \cite[Chapter 8]{pa38}. Secondly and more importantly, we will study the well-posedness problem of the dilatant MHD boundary layer system  (\ref{eq1.1})-(\ref{eq1.2}) using the ultra-parabolic equation theory. In the process of argumentation, the following two fundamental difficulties \cite{AWXY}  were overcome by introducing appropriate variable substitutions.

(i) Maximum principle failure due to simultaneous degeneracy/singularity.

(ii) Lack of BV estimates under Ole\v{i}nik-type conditions.

The last but not the least, the spatiotemporal regularity of bounded variation (BV) solutions in dilatant magnetohydrodynamic (MHD) boundary layers was studied.

\subsection{Ideas of the paper}

By the transformation $u=w^{-\frac{1}{n}}(1-\eta)$, the the dilatant fluids MHD  boundary layer Equation (\ref{eq1.3}) is transferred to an ultra-parabolic equation with the form
\begin{equation}\label{eq1.91}
\frac{\partial u}{\partial t}=\frac{\partial}{\partial x_{2}}\left(a(u,x,t)\frac{\partial u}{\partial x_{2}}\right)+\text{div}(b(u,x,t))+c(u,x,t),\ \ (x,t)\in Q_{T}= \Omega_1\times (0,T),
\end{equation}
where $x\in\Omega_1\subset \mathbb{R}^2$ is a bounded domain, and the double indices of ${i}$ represent the sum from 1 to 2. Then we can study the well-posedness problem of equation (\ref{eq1.91}) subject to the initial value condition
\begin{equation}\label{eq1.92}
u(x,0)=u_{0}(x), \quad x\in \Omega_1,
\end{equation}
and the boundary value condition
\begin{equation}\label{eq1.93}
u(x,t) = 0, \quad (x,t) \in \partial \Omega_1\times (0,T),
\end{equation}
provided that $u_0(x)\in L^{\infty}(\Omega_1)\bigcap BV(\Omega_1)$. Here and the after, $BV$ is short for bounded variation.

Once we have established the well-posedness theory for the ultra-parabolic equation, by a new variables transformation, the dilatant MHD boundary layer equation becomes an ultra-parabolic equation, and we can show that the stability of the entropy solutions may be true even without any boundary value condition.  Moreover, employing with the BV analytic method,  the geometric properties of the discontinuous point of the BV solution are revealed first time.

The structure of this paper is organized as follows: Following this introductory section, in Section 2, we introduce a specific type of entropy solution for the initial-boundary value problem (\ref{eq1.91})-(\ref{eq1.93}). In Section 3, we presents an analysis of the local analytic solution of the dilatant MHD boundary layer system (\ref{eq1.1})-(\ref{eq1.2}).
In Section 4, we address the existence of BV solution for the initial-boundary value problem (\ref{eq1.3})-(\ref{eq1.41}). In Section 5, we study the stability of the BV solution for the initial-boundary value problem (\ref{eq1.3})-(\ref{eq1.41}). At the last section, we study the spatial regularity of $\Gamma_u$ which is the set of all jump points of the BV solution.

\section{ Entropy solution of ultra-parabolic equation}

Ultra-parabolic equations represent a class of partial differential equations (PDEs) that extend beyond the classical parabolic and hyperbolic forms, incorporating higher-order derivatives and mixed-type characteristics. These equations arise in various physical contexts, including plasma physics, quantum field theory, and general relativity.

\subsection{Linear ultra-parabolic equations}

For the linear case, ultra-parabolic equations are included in the second order equation with nonnegative characteristic form in $\Omega\subset \mathbb{R}^m$
\begin{equation}\label{eq20.1}
L(u) = {a^{rs}}(x){u_{{x_r}{x_s}}} + {b^r}(x){u_{{x_r}}} + c(x)u = f(x), x\in\mathbb{R}^m.
\end{equation}
where
 \begin{equation}\label{eq20.2}
{a^{rs}}{\xi _r}{\xi _s} \geqslant 0, \ x\in\Omega
\end{equation}
for any real vector $\xi  = ({\xi _1},{\xi _2}, \cdots,{\xi_m})$.
Naturally, Equation (\ref{eq20.1}) has more information, it contains elliptic equation, parabolic equation, first-order equation (the case ${a^{rs}}{\xi _r}{\xi _s} \equiv 0$), Brown motion equation, Tricomi equation on the half-plane and so on. The first boundary value problem of Equation (\ref{eq20.1}) in
$\Omega$, Fichera \cite{Fi} first made deeply research in this
problem. The classical results on the well-posedness problem of Equation (\ref{eq20.1}) are included in  Ole\v{i}nik-Radkevic's book \cite{O,OR}.

Then, Cosner's paper studied the asymptotic behavior of classical solutions to second-order parabolic equation
\begin{equation}\label{eq20.3}
L[u] = \sum_{i,j=1}^n a^{ij}(x,t) u_{x_i x_j} + \sum_{i=1}^n b^i(x,t) u_{x_i} + c(x,t)u -u_t= 0
\end{equation}
where
$$
\sum_{i,j=1}^n a^{ij}(x,t)\xi_i\xi_j \geq0 \quad \text{for all } \xi \in \mathbb{R}^N.
$$
and the domain $D = \Omega \times (0,T)$, $\Omega \subseteq \mathbb{R}^N$ unbounded.
Coefficients $a^{ij}, b^i, c$ may become unbounded as $|x| \to \infty$.
By generalizing classical Phragmen-Lindelof principle to allow faster (e.g., exponential) growth of coefficients, and
constructing auxiliary/comparison functions to apply the maximum principle in unbounded domains. Cosner extended earlier results by permitting wider growth rates for coefficients (not only polynomial), and provided sufficient conditions for decay, boundedness, or uniqueness of solutions.

If it is required that the differential operator is uniformly very strongly parabolic, i.e.
\begin{equation}\label{eq20.03}
 \sum_{i=1}^Na^{ij}(x,t)\xi_i\xi_j >0, \quad \text{for all } \xi \in \mathbb{R}^N,
 \end{equation}
then Amann's paper \cite{A} developed a functional analytic framework for semilinear parabolic evolution equations with nonlinear boundary conditions
$$
\partial_t u - \sum_{j,k=1}^N\partial_j \left( a_{jk}(x,t) \partial_k u \right) = f(x,t,u,\nabla u), \quad \text{in } \Omega \times (0,T],
$$
$$
\sum_{j,k=1}^Na_{jk}(x,t) v^j \partial_k u = g(x,t,u) \quad \text{on } \partial\Omega \times (0,T],
$$
$$
u(\cdot,0) = u_0 \quad \text{on} \overline{\Omega},
$$
and the ``generalized variation-of-constants" formula is introduced to extend the theory of semilinear parabolic problems to cases with nonlinear boundary conditions, where $\partial_j=\frac{\partial}{\partial x_i}$. In general, by the 1980s, the well-posedness theory for ultra-parabolic equations had become increasingly complete, and research attention began to shift toward nonlinear cases.

\subsection{Nonlinear ultra-parabolic equations}

In 2018, Kim's work \cite{Kk} extended previous linear theories to quasi-linear cases with weaker smoothness assumptions, offering comprehensive regularity results including interior H\"{o}lder continuity with precise weight-based decay rates near boundaries. Some other interesting results can be found in \cite{Mar,PP}.

With the rapid development of the modern theory of nonlinear evolution equations since the 1980s, researchers have begun to consider the well-posedness and regularization problems for nonlinear ultra-parabolic equations. This is particularly reflected in the research progress of the following initial-boundary value problem
\begin{equation}\label{eq20.4}
\frac{\partial u}{\partial t}=\sum_{i,j=1}^N\frac{\partial}{\partial x_{j}}\left(a^{ij}(u,x,t)\frac{\partial u}{\partial x_{i}}\right)
+\text{div}(b(u,x,t))+c(u,x,t),\ \ (x,t)\in Q_{T}=\Omega \times (0,T),
\end{equation}
\begin{equation}\label{eq20.5}
u(x,0)=u_{0}(x), \ \ x\in \Omega,
\end{equation}
\begin{equation}\label{eq20.6}
u(x,t)=g(x,t),\ (x,t)\in \partial \Omega \times (0,T),
\end{equation}
where $\Omega \subset \mathbb{R}^{N}$ is an open bounded domain with
an appropriately smooth boundary $\partial \Omega$, and for any given $(u,x,t)$, $\left(a^{ij}(u,x,t)\right)$ is just a semi-positive matrix, i.e.
\begin{equation}\label{eq20.7}
\sum_{i,j=1}^n a^{ij}(u,x,t)\xi_i\xi_j \geq, 0 \quad \text{for all } \xi \in \mathbb{R}^N.
\end{equation}

In the pioneering works \cite{WZ1,WZ2}, if $g(x,t)=0$ and $|u|<M$ is bounded, by assuming that
\begin{equation}\label{eq20.07}
a^{ij}(u,x,t)\xi_i\xi_j-\delta\sum_{s=1}^{N+1}\sum_{j=1}^{N}(a^{ij}_{x_{s}}(u,x,t)\xi_i)^{2}\geq 0,
\end{equation}
where $x_{N+1}=t$, then Wu-Zhao's established the existence and the uniqueness of BV solution to the problem  (\ref{eq20.4})-(\ref{eq20.6}), provided that the domain $\Omega$ represents a annular characteristics correspond to the boundary value condition. Subsequently, we refined and extended the approach outlined of \cite{WZ1,WZ2} to conduct a deeper investigation in \cite{zz}.
Around 2000, for the Cauchy problem  (\ref{eq20.4})-(\ref{eq20.5}), the stability and continuous dependence estimates for isotropic and anisotropic equations with time-space dependent diffusion coefficients were established by Chen, Karlsen et al in \cite{carr,gchen, pa14, pa13,kar}.

  For the initial-boundary problem (\ref{eq20.4})-(\ref{eq20.6}), without the assumption (\ref{eq20.07}), Carrillo \cite{carr} first studied the existence and stability of weak solutions under the homogenous boundary value condition
  \begin{equation}\label{eq20.8}
u(x,t)=0,\ (x,t)\in \partial\Omega \times (0,T),
\end{equation}
under uniformly very strongly parabolic assumption similar as (\ref{eq20.03}). In 2010s, only if the initial value condition $u_0(x)\in L^{\infty}(\Omega)$, the well-posedness problem of Equation (\ref{eq20.4}) with the general assumption (\ref{eq20.7}) had been studied by Kobayasi-Ohwa \cite{pa21}, Lions-Perthame-Tadmor \cite{pa23} and Li-Wang \cite{pa23}. Since equation (\ref{eq20.4}) is a ultra-parabolic equation, which can be with the degeneracy and singularity, the most important innovative dedication of \cite{pa21,pa22,pa23} lies in that how to explain the boundary value condition (\ref{eq20.6}) or (\ref{eq20.8}).

Combining the ideas both from the study in the linear case (\ref{eq20.1}) (\ref{eq20.3}) and that from the study in the nonlinear case Equation (\ref{eq20.4}), under the assumption $u_0(x)\in L^{\infty}(\Omega)\bigcap BV(\Omega)$, instead of the homogenous boundary value condition (\ref{eq20.7}), the author of this paper and his collaborator had studied the stability of entropy solutions for Equation (\ref{eq20.4}) with the initial value condition (\ref{eq20.5}) and a partial boundary value condition
\begin{equation}\label{eq20.9}
u(x,t)=0,\ (x,t)\in \Sigma_p \times (0,T),
\end{equation}
in \cite{Z01}-\cite{zf1}. Here, $\Sigma_{p}$ is an open subset of $\partial \Omega$ in the sense of the induced topology of $\mathbb{R}^{N}$. Once again, since Equation (\ref{eq20.4}) is a ultra-parabolic equation, which can be with the degeneracy and singularity, we have paid much attention on how to explain the boundary value condition (\ref{eq20.9}) and found the explicit expression of $\Sigma_p$ in (\ref{eq20.9}).

In last ten years, the author of this paper further developed Wu's BV analysis framework? to study the well-posedness of BV solutions of the initial-boundary value problem (\ref{eq20.4})-(\ref{eq20.6}) in \cite{Z01}-\cite{zf1}, provided that $a^{ij}(u,x,t)$ and $\vec{b}(u,x,t)$ are imposed some other limitations.

Obviously, the ultra-parabolic Equation (\ref{eq1.91}) considered in our paper is just a special case of Equation (\ref{eq20.4}), i.e., $N=2$, and
$$
(a^{ij})=\left(
\begin{array}{cc}
0 & 0 \\
0 & \ \ a(u,x,t)
\end{array}
\right).
$$
Now, we consider the solution of Equation (\ref{eq1.91}) in
$u\in BV(Q_{T})$, where $Q_{T}=\Omega_1\times (0,T)$, $\Omega_1$ is bounded
domain in $\mathbb{R}^{2}$.  As in \cite{Z01}-\cite{zf1}, we denote $\Gamma_{u}$ as the set of all jump points of $u\in BV(Q_{T}),v$
the normal of $\Gamma_{u}$ at $X=(x,t)$, $u^{+}(X)$ and $u^{-}(X)$
the approximate limits of $u$ at $X\in \Gamma_{u}$ with respect to
$(v,Y-X)>0$ and $(v,Y-X)<0$ respectively. Then,
 for continuous function
$p(u,x,t)$ and $u\in BV(Q_{T})$, as \cite{28,WZ},  we call
\begin{equation*}
\widehat{p}(u,x,t)=\int_{0}^{1}p(\tau u^{+}+(1-\tau )u^{-},x,t)d\tau,
\end{equation*}
as the composite mean value of $p$. Moreover, if
$f(s)\in C^{1}( \mathbb{R}),\;u\in BV(Q_{T})$, then $f(u)\in
BV(Q_{T})$ and
\begin{equation*}
\frac{\partial f(u)}{\partial x_{i}}=\widehat{f^{\prime
}}(u)\frac{\partial u}{\partial x_{i}},\;i=1, 2, 3,
\end{equation*}
where $x_{3}=t$.
For given $t$, we denote $\Gamma_{u}^{t},\;H^{t},(v_{1}^{t},v_{2}^{t})$ and
$u_{\pm}^{t}$ as all jump points of $u(\cdot,t)$, Housdorff measure
of $\Gamma_{u}^{t}$, the unit normal vector of $\Gamma_{u}^{t}$, and
the asymptotic limit of $u(\cdot,t)$ respectively.

By the parabolically regularized method used in \cite{Z0,zf1}, we can prove

\begin{proposition}\label{t3.8} If $a(s,x,t) \in C(\mathbb{R}\times \overline{Q}_T)$,  $a_{x_i}(\cdot, x,t)\in C(Q_T)$, $b_{i}(x) \in C^1(\mathbb{R}\times\overline{\Omega})$, $c(s,x,t)\in C(\mathbb{R}\times\overline{Q}_T)$, $u_{0}(x)\in L^{\infty}(\Omega)$,
then Equation (\ref{eq1.91}) with the initial value condition (\ref{eq1.92}) has an entropy solution satisfying
\begin{equation}\label{eq290}
\frac{\partial}{\partial x_2} A(u,x,t)\in L_{loc}^{2}(Q_{T}),
\end{equation}
where $A(u,x,t)=\int_{0}^u a(s,x,t)ds$.
\end{proposition}

The details are omitted here. By the classical Kruzkov bi-variables method \cite{Kru}, we can show that

\begin{proposition}\label{t3.9}  Suppose that $a(s,x,t)\in C(\mathbb{R}\times \overline{Q}_T)$, $b_{i}(s,x,x)\in C^{1}(\mathbb{R}\times\overline{Q}_T)$, $a_{x_i}(\cdot, x,t)\in C(Q_T)$, $c(s,x,t)$ is bounded. Moreover, when $|s|<M$, supposed that $|a_{x_i}(s,x,t)|\leq c(M)$ and
\begin{equation*}%\label{eq290}
(\sqrt{a(s,x,t)})_{x_i}\in L^2(Q_T),\,\  i=1,2,\cdots, N,
\end{equation*}
where $M$ is a given positive constant. If  $u(x,t)$ and $v(x,t)$ are two solutions of Equation (\ref{eq1.91}) with the initial values $u_{0}(x)\in L^{\infty}(\Omega_1)$ and $v_{0}(x)\in L^{\infty}(\Omega_1)$ respectively, under the same homogeneous boundary condition
\begin{equation}\label{eq1.7100}
u(x,t)=v(x,t)=0, (x,t)\in\partial \Omega_1\times (0,T)
\end{equation}
then the stability of entropy solutions is true in the sense of that
\begin{equation}\label{eq291}
\int_{\Omega_1}\mid u(x,t)-v(x,t)\mid dx\leq c\int_{\Omega_1}\mid
u_{0}(x)-v_{0}(x)\mid dx.
\end{equation}
\end{proposition}

For simplicity of the paper, we also omitted the details here.

Once again, it is emphasized that, since Equation (\ref{eq1.91}) is a strongly degenerate parabolic equation, the usual Dirichlet boundary value condition (\ref{eq20.6}), i.e.
\begin{equation*}%\label{eq1.710}
u(x,t) = 0, \quad (x,t) \in \partial\Omega_1\times (0,T),
\end{equation*}
is overdetermined, only a partial boundary value condition (\ref{eq20.9}) is enough to ensure that the entropy solution is unique and stable. The issue that needs to be addressed is to find the explicit submanifold $\Sigma_p$ in (\ref{eq20.9}). For example, by developing Kruzkov's bi-variables method used in \cite{pa40,zf1}, if $b_i(u,x,t)=f_i(x)u$, then we can choose
\begin{equation}\label{eq292}
\Sigma_p=\{x\in \partial \Omega_1: f_i(x)n_i<0\},
\end{equation}
and $\vec{n}=\{n_i\}$ is the inner normal vector of $\Omega$. If $a(u,x,t)=a(x,t)$ and $a(x,t)|_{x\partial \Omega}=0$, Equation (\ref{eq1.91}) is simplified to a linear degenerate parabolic equation, by the related well-posed theory established in \cite{Fi,O,OR}, we know the partial boundary value condition (\ref{eq20.9}) with $\Sigma_p$ in (\ref{eq292}) is optimal. However, since Equation (\ref{eq1.91}) is with strongly nonlinear property, the situation becomes completely different. Just we had pointed out that in \cite{pa40,zf1}, for some domain $\Omega$, the stability of entropy solutions can be true even without any boundary value condition. We will use such an idea to study the stability of BV solution matching up with the dilatant MHD boundary layer Equation (\ref{eq1.3}).

 In a word, for a ultra-parabolic equation, since it may  be with the strong degeneracy or the singularity, for a global solution $u\in BV(Q_{T})\cap L^{\infty}(Q_{T})$, $u$ is not a classical solution generally. Given this, investigating the spatial structure of the discontinuities of this global solution undoubtedly holds significant importance for revealing the properties of the solutions to the ultra-parabolic equation.

\subsection{The geometric properties of $\Gamma_u$ }

In this section below, we study the geometric properties of $\Gamma_u$ which is the set of all jump points of the entropy solution $u\in BV(Q_T)$ to Equation (\ref{eq1.91}).

\begin{theorem}\label{t3.10}  Let $u$ be an entropy solution of Equation (\ref{eq1.91}) with the initial value condition (\ref{eq1.92}). If all assumptions in Proposition \ref{t3.8} are satisfied, then
$$
\int_{u^{-}}^{u^{+}}a(s,x,t)dsv_{2}=\left[A(u^{+},x_1,x_2,t)-A(u^{-},x_1,x_2,t)\right]v_{2}=0,\;\;a.e.\;\;\Gamma_{2},
$$
in the sense of 2-dimensional Hausdorff measure a.e. on $\Gamma_{u}$, where $\vec{v}=\{v_1,v_2\}$ is the normal vector of $\Gamma_u$.
\end{theorem}

\begin{proof} Denote
$$
\Gamma_{1}=\{(x_1,x_2,t)\in \Gamma_{u};\;\;v_{1}(x_1,x_2,t)=v_{2}(x_1,x_2,t)=0\},
$$
$$
\Gamma_{2}=\{(x_1,x_2,t)\in \Gamma_{u};\;\;v
_{1}^{2}(x_1,x_2,t)+v_{2}^{2}(x_1,x_2,t)>0\}.
$$

By denoting $H(\Gamma_{1})$ denotes the
Hausdorff measure of $\Gamma_{1}$, we first prove $H(\Gamma_{1})=0$. Since any measurable subset of
$\Gamma_{1}$ can be expressed as the union of a Borel set and a set
of measure zero, it suffices to prove $H(U)=0$ for any Borel subset
$U$ of $\Gamma_{1}$. We may suppose $\overline{U}$ is compact. By
Lemma 3.7.8 in \cite{WZ}, for any bounded function $f(x_1,x_2,t)$, which is
measurable with respect to measure $\frac{
\partial u}{\partial x_{i}}, i=1, 2$, we have
\begin{equation}\label{eq293}
\int_{U}f(x_1,x_2,t)\frac{\partial u}{\partial
x_{i}}=\int_{0}^{T}dt\int_{U^{t}}f(x_1,x_2,t)\frac{\partial u}{\partial
x_{i}},
\end{equation}
where $U^{t}=\{(x_1,x_2):\;\;(x_1,x_2,t)\in U\}$. By \cite{WZ}, for any Borel
subset $S\subset U$,
$$
\frac{\partial u}{\partial
x_{i}}(S)=\int_{S}(u^{+}(x_1,x_2,t)-u^{-}(x_1,x_2,t))\nu
_{i}dH,\;\;\;\frac{\partial u(\cdot,t)}{\partial x_{i}}(S^{t})=
\int_{S^{t}}(u_{+}^{t}-u_{-}^{t})\nu _{i}dH^{t}.
$$
Equality (\ref{eq293}) is equivalent to
$$
\int_{U}f(x_1,x_2,t)(u^{+}(x_1,x_2,t)-u^{-}(x_1,x_2,t))\nu _{i}dH
$$
$$
=\int_{0}^{T}dt\int_{U^{t}}f(x_1,x_2,t)(u_{+}^{t}(x_1,x_2,t)-u_{-}^{t}(x_1,x_2,t))\nu
_{i}^{t}dH^{t}.
$$
The definition of $\Gamma_{1}$ implies that the left hand side
vanishes, so we have
$$
\int_{0}^{T}dt\int_{U^{t}}f(x_1,x_2,t)(u_{+}^{t}(x_1,x_2,t)-u_{-}^{t}(x_1,x_2,t))\nu
_{i}^{t}dH^{t}=0.
$$
Let $\chi_{U}(x_1,x_2,t)$ be the characteristic
function of $U$. Choosing
$$f(x_1,x_2,t)=\chi
_{U}(x_1,x_2,t)\text{sgn}(u_{+}^{t}(x_1,x_2,t)-u_{-}^{t}(x_1,x_2,t))\text{sgn}\nu_{i}^{t},
$$
 we have
\begin{equation}\label{eq295}
\int_{G}dt\int_{U^{t}}|u_{+}^{t}(x_1,x_2,t)-u_{-}^{t}(x_1,x_2,t)|(|\nu
_{1}^{t}|+|v_2^{t}|)dH^{t}=0,
\end{equation}
by summing up for $i$ from $1$ up to $2$. Here $G$ is the projection of $U$ on the $t$-axis. Equality (\ref{eq295}) implies
mes$G=0$. For any $\alpha ,\beta $ with $0<\alpha <\beta <T$, we
choose $\psi_{j}(t)\in C_{0}^{\infty}(0,T)$ such that
$$
0\leq \psi_{j}(t)\leq 1,\;\lim\limits_{j\rightarrow \infty }\psi
_{j}(t)=\chi _{(\alpha ,\beta)}(t),\;\forall t\in (0,T),
$$
and choose $\phi_{n}\in C_{0}^{\infty }(Q_{T})$ such
that
$$
\mid \phi_{n}(x_1,x_2,t)\mid \leq 1,\;\lim\limits_{n\rightarrow \infty
}\phi_{n}=\chi _{U}\; \ \text{in}\  L^{1}(Q_{T},\mid \frac{\partial
u}{\partial t}\mid).
$$
Now, $u$ is the BV-solution of Equation (\ref{eq1.91}), by multiplying Equation (\ref{eq1.91}) with $\phi_{n}(x_1,x_2,t)\psi_{j}(t)$, we have
\begin{eqnarray*}
&&\iint_{Q_{T}}\phi_{n}(x_1,x_2,t)\psi_{j}(t)\frac{\partial u}{\partial
t}=-\iint_{Q_{T}}b_i(u,x,t)\partial_{x_i}\phi_{n}\psi_{j}(t)dxdydt\\
&&+\iint_{Q_{T}}\left[A(u,x_1,x_2,t)\partial_{x_2x_2}\phi_{n}(x_1,x_2,t)-\int_0^ua_{x_2}(s,x_1,x_2,t)\partial_{x_2}\phi_{n}(x_1,x_2,t)ds\right]\psi_{j}(t)dxdydt
\\
&&+\iint_{Q_{T}}c(u,x,t)\phi_{n}(x_1,x_2,t)\psi_{j}(t)dxdydt.
\end{eqnarray*}

Letting $j\rightarrow \infty $ leads to
\begin{eqnarray*}
&&\iint_{Q_{T}}\phi_{n}(x_1,x_2,t)\chi_{[\alpha,\beta]}(t)\frac{\partial u}{\partial
t}=-\iint_{Q_{T}}b_i(u,x,t)\partial_{x_i}\phi_{n}\chi_{[\alpha,\beta]}(t)dxdydt\\
&&+\iint_{Q_{T}}\left[A(u,x_1,x_2,t)\partial_{x_2x_2}\phi_{n}(x,y,t)-\int_0^ua_{x_2}(s,x_1,x_2,t)\partial_{x_2}\phi_{n}(x_1,x_2,t)ds\right]
\chi_{[\alpha,\beta]}(t)dxdydt\\
&&
+\iint_{Q_{T}}c(u,x,t)\phi_{n}(x_1,x_2,t)\chi_{[\alpha,\beta]}(t)dxdydt.
\end{eqnarray*}

Clearly, this equality also holds if $[\alpha ,\beta]$ is replaced
by $ (\alpha,\beta)$ and hence it holds even if $[\alpha ,\beta]$
is replaced by any open set $I$ with $\overline{I}\subset (0,T)$.
Since $G$ is a Borel set, by approximation we may conclude that
\begin{eqnarray*}
&&\iint_{Q_{T}}\phi_{n}(x_1,x_2,t)\chi_{G}(t)\frac{\partial u}{\partial
t}=-\iint_{Q_{T}}b_i(u,x,t)\partial_{x_i}\phi_{n}\chi_{G}(t)dxdydt\\
&&+\iint_{Q_{T}}\left[A(u,x_1,x_2,t)\partial_{x_2x_2}\phi_{n}(x_1,x_2,t)-\int_0^ua_{x_2}(s,x_1,x_2,t)\partial_{x_2}\phi_{n}(x_1,x_2,t)ds\right]\chi_{G}(t)dxdydt
\\
&&+\iint_{Q_{T}}c(u,x,t)\phi_{n}(x_1,x_2,t)\chi_{G}(t)dxdydt.
\end{eqnarray*}

Since  $\text{mes}G=0$, the three terms on the right hand vanish and
$$
\iint_{Q_{T}}\phi_{n}(x_1,x_2,t)\chi_{G}(t)\frac{\partial u}{\partial
t}=0.
$$
Letting $n\rightarrow \infty $ gives
$$
\iint_{U}\frac{\partial u}{\partial t}=\iint_{Q_{T}}\chi
_{U}(x_1,x_2,t)\chi_{G}\frac{\partial u}{\partial t}=0.
$$
Hence
$$
\int_{U}(u^{+}(x_1,x_2,t)-u^{-}(x,y,t))\nu_{t}dH=0,
$$
which implies $H(U)=0$ and $H(\Gamma_{1})=0$ by the arbitrariness of
$U$.

Next we prove $ H(\Gamma_{2})=0$. Let $U$ be any Borel subset of
$\Gamma_{2}$ which is compact in $Q_{T}$. Since $U$ is a set of
$3$-dimensional measure zero, by (\ref{eq290} , we have
$$
\iint_{U}\partial_{x_2}A(u,x_1,x_2,t) dxdydt=0,
$$
and hence
\begin{equation}\label{eq296}
\begin{split}
&\int_{U}\left[A(u^{+},x_1,x_2,t)-A(u^{-},x_1,x_2,t)\right]v_2dH
\\
=&\int_{U}\int_{u^{-}}^{u^{+}}a(s,x,t)dsv_2dH
\\
=&\int_{0}^{T}\int_{U^{t}}\int_{u^{-}}^{u^{+}}a(s,x,t)dsv_1^{t}dH^{t}dt
\\
=&0.
\end{split}
\end{equation}
By the arbitrariness of $U\subseteq\Gamma_{2}$,
$$
\int_{u^{-}}^{u^{+}}a(s,x,t)dsv_2=0,\;\;a.e.\;\;\Gamma_{2}.
$$
Thus the theorem is proved.
\end{proof}

By the way, from (\ref{eq296}), we have

\begin{corollary}\label{c3.11}  Let $u$ be an entropy solution of  Equation (\ref{eq1.91}) with the initial value condition (\ref{eq1.92}). If $\frac{\partial}{\partial s}a(s,x_1,x_2,t)\geq c>0$, then for every given $t\in [0,T)$,
\begin{equation}\label{eq297}
v_2^{t}=0,\;\;
1-\text{dimensional Hausdorff measure a.e. on\ }
\Gamma_{2}^{t}.
\end{equation}
\end{corollary}

This fact means that the jump points of $u$, for every given $t\in
[0,T)$, $\Gamma_{2}^{t}$ is parallel to the $x-$ axis.

\section{Local analytic solution of dilatant MHD boundary layer system}

This section initiates the investigation by leveraging methodologies analogous to those applied in the Prandtl system, as detailed in \cite[Chapter 4]{pa38}.
The primary objective centers on establishing the existence of a local analytic solution for the dilatant magnetohydrodynamic (MHD) boundary layer system, as formulated in system (\ref{eq1.1})-(\ref{eq1.2}). The term ``local" here specifically denotes that the temporal upper bound $T$ is contingent upon the initial and boundary data specifications, including $u_0, v_0, u_1$ and the external flow parameter $U$. Certain procedural intricacies closely mirror arguments presented in  \cite{pa38} and are thus omitted for conciseness.

\subsection{Solution characterization and discretization approach}

\begin{definition}\label{def2.1} A function $w(\tau, \xi, \eta)$ qualifies as a solution to the initial-boundary value problem (\ref{eq1.3})-(\ref{eq1.41}) if it satisfies:

$\bullet$ Continuity across the domain  $\overline{\Omega}$.

 $\bullet$ Bounded weak derivatives $w_{\tau}, w_{\xi}, w_{\eta}$, with $w_{\eta}$ maintaining continuity at  $\eta=0$ and a bounded weak derivative $w_{\eta\eta}$ in $\overline{\Omega}$.

 $\bullet$ Almost everywhere satisfaction of Equation (\ref{eq1.3}).

 $\bullet$ Boundary and initial conditions (\ref{eq1.4})-(\ref{eq1.41}) fulfilled in the trace sense.

\end{definition}

 Mirroring the methodology of  Ole\v{i}nik-Samokhin \cite{pa38}, we adopt Rothe's method, letting $f^{m,k}(\eta)=f(mh,kh,\eta)$ with step size $h>0$, reformulating the problem into the iterative ODE system
 \begin{equation}\label{eq2.5}
\begin{split}
&n\nu U^{\frac{1-n}{n}}(w^{m-1}+h)^{\frac{1+n}{n}}w^{m,k}_{\eta\eta}-\frac{w^{m,k}-w^{m-1,k}}{h}-\eta U^{m,k}\frac{w^{m,k}-w^{m,k-1}}{h}
\\
&+A^{m,k}w_{\eta}^{m,k}+B_1^{m,k}w^{m,k}
\\
=&0,
\end{split}
\end{equation}
subject to the constraints
\begin{equation}\label{eq2.6}
w^{m,k}(1)=0, \ k_0\rho^{-1}|w^{m-1,k}|^{\frac{1-n}{n}}ww_{\eta}-v_0^{m,k}|w^{m-1,k}|^{\frac{1-n}{n}}w^{m-1,k}(0)+C^{m,k}=0,
\end{equation}
with
\begin{equation}\label{eq2.7}
w^{0,k}=w_0^{h}(kh,\eta), \ m=1,2,\cdots, [T/h];\ k=0,1,2,\cdots,[X/h].
\end{equation}
Here $w_0^h=w_0(\xi,\eta)$  is a smooth approximant converging uniformly to $w_0$ in the domain $\{0<\xi<X,0<\eta<1\}$ as $h\rightarrow 0$.

Given the monotonicity condition
\begin{equation}\label{eq0.03}
\partial_yu_0(x,y)>0, \quad \partial_y u_1(y,t)>0,
\end{equation}
 and the Ole\v{i}nik assumption (\ref{eq9.100}), one can show there is a solution $w^{m,k}$ of the problem (\ref{eq2.5})-(\ref{eq2.7}), and an inductive framework yields these pivotal lemmas:

\begin{lem}\label{lem2.2}
Assuming boundedness of $A,B_1,C, v_0$ over $\Omega$ and continuity of $w_0^h$ in $\eta\in [0,1]$ with
$$
K_1(1-\eta)^{n}\leq w_0^h\leq K_2(1-\eta)^{n}.
$$
the discretized problem \ref{eq2.5})-(\ref{eq2.7}) admits a solution for $mh\leq T_0$ with small enough $h$, where $T_0>0$ depends on the problem data. The solution meets
 \begin{equation}\label{eq2.8}
V(\eta,mh)\leq w^{m,h}\leq V_1(\eta,mh)
\end{equation}
with $V$ and $V_1$ being continuous functions in $\overline{\Omega}$, positive for $\eta<1$ and satisfying near $\eta=1$
 $$V\equiv K_3(1-\eta)^{n}, V_1\equiv K_4(1-\eta)^{n}.$$
\end{lem}

\begin{lem}\label{lem2.3} Under enhanced the conditions of Lemma \ref{lem2.2}, the functions $a,b,c,v_0,w_0$ have bounded first order derivatives, $|w_{0\xi}|\leq K_5(1-\eta)^{n}$, $w_0(\xi,1)=0$, $w_0w_{0\eta\eta}$ is bounded in $\Omega$, and compatibility via
$$
n\nu w_0^{\frac{1}{n}}w_{0\eta}-v_0|w_0|^{\frac{1-n}{n}}w_0+C=0, \ \text{for}\ \tau=0, \eta=0,
$$
then the derivatives
$$
w_{\eta}^{m,k}, \ \frac{w^{m,k}-w^{m,k-1}}{h},\ \frac{w^{m,k}-w^{m-1,k}}{h}, \ (1-\eta+h)w_{\eta\eta}^{m,k},
$$
remain uniformly bounded in $\Omega$ for $mh\leq T_1$ and $h\leq h_0$, where $T_1\leq T_0$,  $T_1$ and $h_0$ are date-determined from the problem (\ref{eq1.3})-(\ref{eq1.41}).
\end{lem}

Building on Lemmas \ref{lem2.2} and \ref{lem2.3}, and employing the linearized expansion technique from  \cite[Theorem 4.1.3 ]{pa38}, we derive the core existence result:

\begin{theorem}\label{thm2.4} Under the conditions of Lemmas \ref{lem2.2} and \ref{lem2.3}, the initial-boundary value problem
 (\ref{eq1.3})-(\ref{eq1.41}) in $\Omega$ with $T=T_{1}$, possesses a solution $w$ characterized by that: $w$ is continuous in $\Omega$,
\begin{equation}\label{eq8.31}
C_{1}(1-\eta)^{n}\leq w\leq C_{2}(1-\eta)^{n},\; C_{i}=\text{const}>0,
i=1,2;
\end{equation}
the weak derivatives  $w_{\eta },w_{\tau },w_{\xi }$ are bounded and satisfy
\begin{equation*}%\label{eq8.32}
\mid w_{\xi }\mid \leq C_{3}(1-\eta)^{n},\text{ }\mid w_{\tau}\mid
\leq C_{4}(1-\eta)^{n}\text{\ , }C_{i}=\text{const}>0,
i=3,4;
\end{equation*}
the derivatives $w_{\eta }$ is continuous in $\eta <1$; conditions
(\ref{eq1.4})-(\ref{eq1.41}) hold for $w$; the weak derivative $w_{\eta \eta }$ exists
and $ww_{\eta \eta }$ is bounded in $\Omega $; Equation (\ref{eq1.3})
holds almost everywhere in $ \Omega $.
\end{theorem}

However, since we consider the case of $n>1$, the uniqueness of the analytic solution described as in Theorem \ref{thm2.4} are not able to prove by a similar method of Theorem 4.1.3 in \cite{pa38}. The uniqueness of the analytic solution will be deduced from the stability of weak solutions (entropy solutions) which will be studied in Section 4.

\subsection{Transition to the original boundary layer system}

We now revert to the governing dilatant fluid boundary layer system itself. The central theorem follows:

\begin{theorem}\label{thm2.5} Assuming:

$\bullet$ Boundedness of  $U_{x},U_{t}/U,v_{0}$ and their $t,x$-partial derivatives in $D$.

$\bullet$ Asymptotic behavior: $u_{0}(x,y)\rightarrow U(x,0)$ as $y\rightarrow \infty$.

$\bullet$ Continuity: $u_{0}=0$ for $y=0; u_{0}/U,u_{0y}/U$ are continuous in $\bar{D}$.

$\bullet$ Positivity constraint: $u_{0y}>0$ for \ $y\geq 0,x>0$,
\begin{equation*}
K_{1}(U(x,0)-u_{0}(x,y))\leq u^n_{0y}(x,y)\leq K_{2,}(U(x,0)-u_{0}(x,y))
\end{equation*}
with positive constants $K_{1}$\ and $K_{2}$.

$\bullet$ Boundedness of derivatives $u_{0y},u_{0yy},u_{0yyy},$ $u_{0x},u_{0xy}$ and the
ratios
\begin{equation*}
\frac{u_{0y}^{n-1}u_{0yy}}{u_{0y}},\text{ }\frac{u_{0y}^{2n-1}u_{0yyy}-(2-n)u_{0y}^{2(n-1)}u_{0yy}^{2}}{u_{0y}}
\end{equation*}
are bounded for $0\leq x\leq X,0\leq y<\infty $.

$\bullet$ Satisfied compatibility:
\begin{equation*}
v_{0}(x,0)u_{0y}(x,0)=-p_{x}(x,0)+n\nu u_{0y}^{n-1} u_{0yy}(x,0)-d^2u_0,
\end{equation*}
and let
\begin{equation*}
\left|
\frac{n(u_{0yx}-u_{0x}u_{0yy})u_{0y}^{n-1}}{u_{0y}}+U_{x}\frac{(u_{0}u_{0yy}-\frac{2n}{n+1}u_{0y}^{2})u_{0y}^{n-1}
}{Uu_{0y}}\right| \leq K_{5}(U-u_{0}(x,y)).
\end{equation*}

Then, the problem (\ref{eq1.1})-(\ref{eq1.2}) in $D$  possesses a solution pair ( $u$, $v$ ) exhibiting:

$\bullet$ Continuity and boundedness of  $u/U$\ $,u_{y}/U$ in $\bar{D}$.

$\bullet$ $u_{y}/U>0$ \ for $y\geq 0$;
$u_{y}/U\rightarrow 0$ as $y\rightarrow \infty $.

$\bullet$ $u=0$ for $y=0$;
$v$ is continuous in $y$ and bounded for bounded $y$.

$\bullet$ Bounded weak derivatives $u_{t},u_{x},u_{yt},u_{yx},u_{yy},u_{yyy},v_{y}$ in $D$.

 $\bullet$ Equations in system (\ref{eq1.1})
hold almost everywhere; in $ D $; the functions
$u_{t},u_{x},v_{y},u_{yy}$ are continuous with respect to $y$.

$\bullet$ With the boundedness of
\begin{equation}\label{eq8.37}
\frac{u_{yy}u_{y}^{n-1}}{u_{y}},\ \frac{u_{y}^{2n-1}u_{yyy}-(2-n)u_{y}^{2(n-1)}u_{yy}^{2}}{u_{y}}
\end{equation}
and the following inequalities hold:
\begin{equation}\label{eq8.38}
C_{1}(U(x,t)-u(x,y,t)) \leq u^n_{y}(x,y,t)\leq
C_{2}(U(x,t)-u(x,y,t)),
\end{equation}
\begin{equation}\label{eq8.39}
 \exp (-C_{2}y) \leq 1-\frac{u(x,y,t)}{U(x,t)}\leq \exp
(-C_{1}y),
\end{equation}
\begin{equation}\label{eq8.40}
\left|
\frac{u_{yt}u_{y}^n-u_{t}u_{yy}u_{y}^{n-1}}{u_{y}}+U_{t}\frac{(u_{yy}u-\frac{2}{n+1}u_{y}^{n+1})u_{y}^{n-1}}{
u_{y}U}\right|\leq C_{3}(U-u),
\end{equation}
\begin{equation}\label{eq8.411}
\left|
\frac{u_{yx}u_{y}^n-u_{x}u_{y}^{n-1}u_{yy}}{u_{y}}+U_{x}\frac{(u_{yy}u-\frac{2}{n+1}u_{y}^{n+1})u_{y}^{n-1}}{
u_{y}U}\right| \leq C_{4}(U-u).
\end{equation}
\end{theorem}

\begin{proof} Although this proof aligns structurally with \cite[Theorem 4.1.4]{pa38},
the implementation of the Crocco transformation in the form
$$
w(\xi, \eta,\tau)=w(x,\frac{u}{U},t)=\frac{|u_y|^{n-1}u_y}{U^{\frac{2n}{n+1}}},
$$
in lieu of $w=\frac{u_y}{U}$ (used in the Prandtl system in \cite{pa38}), necessitates distinct computational treatments. Under the theorem's premise, $w_0=\frac{u_{0y}^{n}}{U}$  meets the prerequisites of Theorem \ref{thm2.5}. Consequently, the initial-boundary value problem (\ref{eq1.3})-(\ref{eq1.41}) is solvable via $w$.

Without loss the generality, we may only discuss that $u_y\geq 0$ and
$$
w(\xi, \eta, \tau)=w(x,\frac{u}{U},t)=\frac{u_y^{n}}{U^{\frac{2n}{n+1}}},\ u_y=U^{\frac{2}{n+1}}w^{\frac{1}{n}}.
$$
If not, only by a minor version, the following proof also can be true.

Since
\begin{equation}\label{eq8.41}
U^{\frac{1-n}{1+n}}y=\int_0^{\frac{u}{U}}\frac{ds}{w^{\frac{1}{n}}(x,s,t)},
\end{equation}
and
 $$
w_{\eta}=\left(\frac{u_y^n}{U^{\frac{2n}{n+1}}}\right)_{y}\frac{\partial y}{\partial \eta}=\left(\frac{u_y^n}{U^{\frac{2n}{n+1}}}\right)_{y}\frac{1}{\frac{\partial \eta}{\partial y}}
=U^{-\frac{2n}{1+n}}nu_y^{n-1}u_{yy}\frac{U}{u_y}=nU^{\frac{1-n}{1+n}}u_y^{n-2}u_{yy}.
$$
we have
\begin{equation}\label{eq8.42}
u_{yy}=U^{\frac{2}{n+1}}\frac{1}{n}w^{\frac{1}{n}-1}w_{\eta}\eta_{y}=\frac{1}{n}U^{\frac{2}{n+1}-1}w^{\frac{1}{n}-1}w_{\eta}u_{y}
=\frac{1}{n}U^{\frac{n-1}{n+1}}u_y^{1-n}w_{\eta},
\end{equation}
and
\begin{equation}\label{eq8.43}
\begin{split}
&u_{yyy}=\frac{1}{n}U^{\frac{n-1}{n+1}}(2-n)u_y^{1-n}u^2_{yy}w_{\eta}+\frac{1}{n}U^{\frac{n-1}{n+1}}u_y^{2-n}w_{\eta\eta}u_yU^{-1}
\\
=&n(2-n)u_y^{-1}u^2_{yy}+\frac{1}{n}U^{-\frac{2}{n+1}}u_y^{3-n}w_{\eta\eta}
\end{split}
\end{equation}

Meanwhile, by that $u_y=U^{\frac{2}{n+1}}w^{\frac{1}{n}}$, we have
\begin{equation}\label{eq8.44}
\begin{split}
&u_{yt}=\frac{1}{n}w^{\frac{1}{n}-1}(w_{\tau}+w_{\eta}\eta_{t})U^{\frac{2}{n+1}}+w^{\frac{1}{n}}\frac{2}{n+1}U^{\frac{1-n}{n+1}}U_t
\\
=&\frac{1}{n}w^{\frac{1}{n}-1}\left(w_{\tau}+w_{\eta}\frac{1}{U^2}(u_tU-uU_t)\right)U^{\frac{2}{n+1}}+\frac{2}{n+1}U^{\frac{1-n}{n+1}}w^{\frac{1}{n}}U_t
\\
=&U^{\frac{2}{n+1}}\frac{1}{n}w^{\frac{1}{n}-1}\left(w_{\tau}+\frac{1}{U}w_{\eta}u_t-w_{\eta}u\frac{U_t}{U^2}\right)
+\frac{2}{n+1}U^{\frac{1-n}{n+1}}w^{\frac{1}{n}}U_t
\end{split}
\end{equation}
\begin{equation}\label{eq8.45}
\begin{split}
&u_{yx}=\frac{1}{n}w^{\frac{1}{n}-1}\left(w_{\xi}+w_{\eta}\frac{1}{U^2}(u_xU-uU_x)\right)U^{\frac{2}{n+1}}+w^{\frac{1}{n}}\frac{2}{n+1}U^{\frac{1-n}{n+1}}U_x
\\
=&U^{\frac{2}{n+1}}\frac{1}{n}w^{\frac{1}{n}-1}\left(w_{\xi}+\frac{1}{U}w_{\eta}u_x-w_{\eta}u\frac{U_x}{U^2}\right)
+\frac{2}{n+1}U^{\frac{1-n}{n+1}}w^{\frac{1}{n}}U_x.
\end{split}
\end{equation}
At the same time, by taking the partial derivatives $\frac{\partial}{\partial t}, \frac{\partial}{\partial x}$ in (\ref{eq8.41}) respectively, we have
\begin{equation}\label{eq8.46}
u_t=u\frac{U_t}{U}+\frac{U}{n}w^{\frac{1}{n}}\int_0^{\frac{u}{U}}\frac{w_{\tau}}{w^{\frac{1}{n}+1}}ds
+\left(\frac{1-n}{1+n}\right)\frac{U_t}{U}w^{\frac{1}{n}}y,
\end{equation}
\begin{equation}\label{eq8.47}
u_x=u\frac{U_x}{U}+w^{\frac{1}{n}}\frac{U}{n}\int_0^{\frac{u}{U}}\frac{w_{\xi}}{w^{\frac{1}{n}+1}}ds
+\left(\frac{1-n}{1+n}\right)\frac{U_x}{U}w^{\frac{1}{n}}y.
\end{equation}

Moreover, if we denote that $I_1=n\nu w^{\frac{1+n}{n}}w_{\eta\eta}=n\nu U^{-2}u_y^{n+1}w_{\eta\eta}$, noticing that
$$
\frac{1}{n}U^{-\frac{2}{n+1}}u_y^{3-n}w_{\eta\eta}\cdot U^{-\frac{2n}{n+1}}n^2\nu u_y^{2n-2} =I_1
$$
multiplying (\ref{eq8.43}) by $U^{n+1}n^2\nu u_y^{2n-2}$, then we have
\begin{equation*}%\label{eq8.48}
\begin{split}
&u_{yyy}U^{-\frac{2n}{n+1}}n^2\nu u_y^{2n-2}
=\left\{\frac{1}{n}U^{-\frac{2}{1+n}}u_y^{3-n}w_{\eta\eta}+n(2-n)u_y^{-1}u_{yy}^2\right\}U^{-\frac{2n}{n+1}}n^2\nu u_y^{2n-2}
\\
=&I_1+n(2-n)u_y^{-1}u_{yy}^2U^{-\frac{2n}{n+1}}n^2\nu u_y^{2n-2}.
\end{split}
\end{equation*}
Then
\begin{equation}\label{eq8.48}
\begin{split}
&I_1=n^2\nu U^{-\frac{2n}{n+1}}u_y^{2n-2}u_{yyy}-n(2-n)u_{yy}^2U^{n+1}n^2\nu u_y^{2n-3}
\\
=&U^{-\frac{2n}{n+1}}\left(n^2\nu\frac{u_y^{2n-1}u_{yyy}-n(2-n)u_{yy}^2u_y^{2n-2}}{u_y}\right).
\end{split}
\end{equation}
From (\ref{eq8.44}),
\begin{equation}\label{eq8.490}
\begin{split}
&w_{\tau}=nU^{-\frac{2}{n+1}}w^{1-\frac{1}{n}}u_{yt}-\frac{2n}{n+1}U^{\frac{1-n}{1+n}}U^{-\frac{2}{n+1}}wU_t-\frac{1}{U}w_{\eta}u_t+w_{\eta}uU_tU^{-2}
\\
=&nU^{-\frac{2n}{n+1}}u_y^{n-1}u_{yt}-\frac{2n}{n+1}U^{-\frac{1+3n}{n+1}}U_tu_y^n+nU^{-\frac{1+3n}{n+1}}U_tuu_{y}^{n-2}u_{yy}-nU^{-\frac{2n}{n+1}}u_y^{n-2}u_tu_{yy}.
\end{split}
\end{equation}
From (\ref{eq8.45}),
\begin{equation}\label{eq8.49}
\begin{split}
&w_{\xi}=nU^{-\frac{2n}{n+1}}u_y^{n-1}u_{yx}-\frac{2n}{n+1}U^{-\frac{1+3n}{n+1}}U_xu_y^n
+nU^{-\frac{1+3n}{n+1}}U_xuu_{y}^{n-2}u_{yy}-nU^{-\frac{2n}{n+1}}u_y^{n-2}u_xu_{yy}
\\
=&nU^{-\frac{2n}{n+1}}u_y^{n-1}u_{yx}-nU^{-\frac{1+3n}{n+1}}\left(u_xU -uU_x\right)u_y^{n-2}u_{yy}-\frac{2n}{n+1}U^{-\frac{1+3n}{n+1}}U_xu_y^n.
\end{split}
\end{equation}
and
\begin{equation}\label{eq8.50}
Aw_{\eta}=\left[\left(\frac{u^2}{U^2}-1\right)U_x+\left(\frac{u}{U}-1\right)\frac{U_t}{U}\right]nU^{\frac{1-n}{1+n}}u_y^{n-2}u_{yy}
\end{equation}
\begin{equation}\label{eq8.51}
B_1w=-\frac{2n}{n+1}\left(\frac{u}{U}U_x+\frac{U_t}{U}\right)\frac{u_y^n}{U^{\frac{2n}{n+1}}}-nd^2u_y^n.
\end{equation}

Since $w$ satisfies (\ref{eq1.3}), substituting the above calculations (\ref{eq8.48})-(\ref{eq8.51}) into (\ref{eq1.3}), we obtain
 \begin{equation}\label{eq8.52}
\begin{split}
&U^{-\frac{2n}{n+1}}\left(n^2\nu\frac{u_y^{2n-1}u_{yyy}-n(2-n)u_{yy}^2u_y^{2n-2}}{u_y}\right)
\\
&-\left(nU^{-\frac{2n}{n+1}}u_y^{n-1}u_{yt}-nU^{-\frac{2n}{n+1}}u_y^{n-2}u_tu_{yy}
+nU^{-\frac{1+3n}{n+1}}U_tuu_{y}^{n-2}u_{yy}
-\frac{2n}{n+1}U^{-\frac{1+3n}{n+1}}U_tu_y^n\right)
\\
&-u\left[nU^{-\frac{2n}{n+1}}u_y^{n-1}u_{yx}-nU^{-\frac{1+3n}{n+1}}\left(u_xU -uU_x\right)u_y^{n-2}u_{yy}-\frac{2n}{n+1}U^{-\frac{1+3n}{n+1}}U_xu_y^n\right]
\\
&+\left[\left(\frac{u^2}{U^2}-1\right)U_x+\left(\frac{u}{U}-1\right)\frac{U_t}{U}\right]nU^{\frac{1-n}{1+n}}u_y^{n-2}u_{yy}
\\
&-\frac{2n}{n+1}\left(\frac{u}{U}U_x+\frac{U_t}{U}\right)\frac{u_y^n}{U^{\frac{2n}{n+1}}}-nd^2u_y^n
\\
=&0
\end{split}
\end{equation}
Rewriting (\ref{eq8.52}) as
 \begin{equation}\label{eq8.53}
\begin{split}
&U^{-\frac{2n}{n+1}}\left\{n^2\nu \frac{u_{yyy}u_y^{2n-1}-(2-n)u_{yy}^2u_y^{2n-2}}{u_y}-\frac{nu_y^nu_{yt}-nu_tu_y^{n-1}u_{yy}}{u_y}\right.
\\
&-\frac{U_t\left(nuu_y^{n-1}u_{yy}-\frac{2n}{n+1}u_y^{n+1}\right)}{Uu_y}-\frac{nuu_{y}^{n}u_{yx}-nuu_xu_y^{n-1}u_{yy}}{u_y}
\\
&-\frac{nU_{x}u^2u_y^{n-1}u_{yy}-\frac{2n}{n+1}U_xuu_y^{n+1}}{Uu_y}
\\
&+\left[\frac{(u^2-U^2)U_{x}}{U}+\frac{u-U}{U}U_t\right]\frac{nu_y^{n-1}u_{yy}}{u_y}
\\
&\left.+\frac{(uU_x+U_t)u_y^n}{U}-nd^2U^{\frac{2n}{n+1}}u_y^n\right\}=0.
\end{split}
\end{equation}

Now, we define the function
\begin{equation}\label{eq8.54}
v=\frac{1}{u_y}\left(-u_t-uu_x+\nu\frac{\partial (|u_y|^{n-1}u_y)}{\partial y}+U_t+UU_x+d^2(U-u)\right)
\end{equation}
differentiating (\ref{eq8.53}) in $y$, we obtain
\begin{equation}\label{eq8.55}
\begin{split}
&v_yu_y+u_yu_x+\frac{u_{yy}}{u_y}\left(-u_t-uu_x+n\nu U_y^{n-1}u_{yy}+U_t+UU_x+d^2(U-u)\right)
\\
&+u_{ty}+uu_{xy}-n\nu (n-1)u_y^{n-2}u_{yy}^2-n\nu u_y^{n-1}u_{yyy}-d^2u_y
\\
=&v_yu_y+u_yu_x+\frac{u_{yy}}{u_y}\left(-u_t-uu_x+U_t+UU_x+d^2(U-u)\right)
\\
&+u_{ty}+uu_{xy}-n\nu (n-1)u_y^{n-2}u_{yy}^2-n\nu u_y^{n-1}u_{yyy}+\frac{u_{yy}}{u_y}n\nu U_y^{n-1}u_{yy}-d^2u_y
\\
=&v_yu_y+u_yu_x+\frac{u_{yy}}{u_y}\left(-u_t-uu_x+U_t+UU_xd^2(U-u)\right)
\\
&+u_{ty}+uu_{xy}+n\nu(2-n)u_y^{n-2}u_{yy}^2-n\nu u_y^{n-1}u_{yyy}-d^2u_y
\\
=&0.
\end{split}
\end{equation}
Multiplying this equality with $nu_y^{n-1}$, and multiplying  (\ref{eq8.53}) by $U^{\frac{2n}{n+1}}$, adding the left-hand sides of these two exported equalities, then we obtain that
\begin{equation}\label{eq8.56}
u_x+v_y=0.
\end{equation}
Equations (\ref{eq8.54}) and (\ref{eq8.56}) make up system (\ref{eq1.1}).
\end{proof}

\section{Global BV solution}\noindent

 In this section, we integrate and utilize some ideas and techniques from references \cite{Z03}, and employ the well-posedness theory of the ultra-parabolic equation in Section 3 to study the existence of global solutions for the dilatant MHD boundary value Equation (\ref{eq1.3}).

  \subsection{The definition of global BV solution}

  Introducing new variables $t=\tau, \xi=x_1,\eta=x_2$, the dilatant MHD boundary layer Equation (\ref{eq1.3}) can be rewritten as
\begin{equation}\label{eq9.0112}
\frac{\partial w}{\partial t}=n\nu |w|^{\frac{1+n}{n}}w_{x_2x_2}-x_2Uw_{x_1}+Aw_{x_2}+B_1w, \ (x,t)\in  Q_T=\Omega_2\times(0,T),
\end{equation}
 where $x=(x_1,x_2)\in\Omega_2=\{0<x_1<X,\ 0<x_2<1\}$. Propose a new variable substitution
 \begin{equation}\label{eq9.0113}
u=w^{-\frac{1}{n}}(1-x_2).\
\end{equation}
Then this transformation converts Equation (\ref{eq9.0112}) into a new parabolic system:
\begin{equation}\label{eq9.112}
\begin{split}
&u_{t}=\frac{\partial}{\partial x_2}\left(\frac{n\nu (1-x_2)^{n+1}}{u^{n+1}}u_{x_2}\right)-\frac{\partial}{\partial x_1}(x_2Uu)
\\
&+\left(1-\frac{1}{n}\right)n\nu \frac{\partial}{\partial x_2}[(1-x_2)^nu^{-n}]+\frac{\partial}{\partial x_2}(Au)
\\
&+\left[x_2U_{x_1}-Ax_2+(1-x_2)^{-1}A-\frac{B_1}{n}\right]u
\end{split}
\end{equation}
subject to the initial value condition
\begin{equation}\label{eq9.113}
u(x,0)=u(x,0)(1-x_2)^{-1}=\frac{(1-x_2)^{-1}}{w^{\frac{1}{n}}_0(x)}=u_{10}(x),\ x\in \Omega_2,
\end{equation}
Dirichlet Boundary Conditions at $x_1=0$,
\begin{equation}\label{eq9.114}
\frac{1}{u}\bigg|_{x_1=0}=\frac{1}{u}(1-x_2)\bigg|_{x_1=0}=\frac{(1-x_2)}{w(t,x_2)^{\frac{1}{n}}},\
\end{equation}
the lateral boundary condition
  \begin{equation}\label{eq9.1140}
\frac{1}{u^n}\bigg|_{x_2=1}=\frac{1}{u^n}(1-x_2)^{n}\bigg|_{x_2=1}=w(1-\eta)^{n}\bigg|_{\eta=1}
\end{equation}
which is positive by (\ref{eq8.31}), and nonlinear boundary condition at $x_2=0$
\begin{equation}\label{eq9.115}
   \left(-n^2\nu u^{(-2-n)}u_{1x_2}+v_0u^{-1}C\right)\bigg|_{x_2=0}=0.
\end{equation}

From the discussion of Section 2 above, by the definition of $u$, we have

\begin{proposition}\label{pro5.1}
Under the assumptions of Lemma \ref{lem2.2} and Lemma \ref{lem2.3}, the initial-boundary value problem
 (\ref{eq9.112})-(\ref{eq9.115}) in $Q_T$ with $T=T_{1}$, admits a analytic solution $u$
such that
\begin{equation*}%\label{eq9.31}
C_{1}\leq u^{-n}\leq C_{2},\; C_{i}=\text{const}>0,\
i=1,2.
\end{equation*}
\end{proposition}

Now, referring to \cite[Definition2.1]{zz}, we can introduce the following new definition of BV solution.

\begin{definition}\label{def6.1} A nonnegative function $u\in BV(Q_{T})\bigcap L^{\infty}(Q_T)$ is said to be a BV
solution of equation (\ref{eq9.112}) with the initial value condition (\ref{eq9.113}), provided that

 1)  $(1-x_2)^{\frac{1+n}{2}}u^{-\frac{1+n}{2}}u_{x_2}\in L^2(Q_T)$.

 2) If $\varphi\in C_{0}^{2}(Q_{T})$, $\varphi_{x_2x_2}\in C(\overline{Q}_T)$ and
$\varphi\geq 0$, for $k\in \mathbb{R}$ and for any small $\zeta>0$ there holds
\begin{equation}\label{eq9.116}
\begin{split}
&\iint\nolimits_{Q_{T}} \left\{I_{\zeta}(u-k)\varphi_{t}+[x_2U\varphi_{x_1}-A\varphi_{x_2}]I_{\zeta}(u-k)\right.
\\
&-(n-1)n\nu (1-x_2)^n\int_k^{u}s^{-(n+1)}S_{\zeta}(s-k)ds
\\
&\left.+n\nu (1-x_2)^{n+1}\int_k^{u}s^{-(n+1)}S_{\zeta}(s-k)ds\varphi_{x_{2}x_{2}}-\frac{n\nu }{u^{n+1}}(1-x_2)^{n+1}u_{x_2}^2S'_{\zeta}(u-k)\varphi\right\}dxdt
\\
-&(n+1)\iint \nolimits_{Q_{T}}n\nu (1-x_2)^n\int_{k}^{u}s^{-(n+1)}S_{\zeta}(s-k)ds\varphi_{x_2}dxdt
\\
-&\iint \nolimits_{Q_{T}}\left(x_2U_{x_1}-A_{x_2}\right)\int_{k}^{u}sS'_\zeta(s-k)\varphi dxdt
\\
+&\iint \nolimits_{Q_{T}}\left(1-\frac{1}{n}\right)n\nu (1-x_2)^n\int_k^{u}s^{-n}S'_{\zeta}(s-k)dsdxdt
\\
+&\iint \nolimits_{Q_{T}}\left[x_2U_{x_1}-A_{x_2}+(1-x_2)^{-1}A-\frac{B_1}{n}\right]u S_{\zeta}(u-k)\varphi dxdt
\\
\geq &0.
\end{split}
\end{equation}

 3) The initial value condition is satisfied in the sense of
\begin{equation}\label{eq9.117}
\lim_{t\rightarrow 0}\int_{\Omega}|
 u(x,t)-u(x,0)| dx=0.
\end{equation}
\end{definition}

\subsection{The existence of global BV solution}

We introduce the modified system from (\ref{eq9.112})-(\ref{eq9.115})
\begin{equation}\label{eq18.9}
\begin{split}
&L(u)=\varepsilon\Delta u+\frac{\partial}{\partial x_2}\left[\frac{(1-x_2)^{n+1}n\nu }{u^{n+1}+\varepsilon}u_{x_2}\right]
\\
&-\frac{\partial}{\partial x_1}(x_2Uu)+\frac{\partial}{\partial x_2}(Au)+\left(1-\frac{1}{n}\right)n\nu \frac{\partial}{\partial x_2}\left[(1-x_2)^n\frac{1}{u^{n}+\varepsilon}\right]
\\
&+\left[x_2U_{x_1}-A_{x_2}+(1-x_2)^{-1}A-\frac{B_1}{n}\right]u-u_{t}=0, \ (x,t)\in Q_T
\end{split}
\end{equation}
with the initial value condition
\begin{equation}\label{eq18.10}
u(x,0)=u(x,0)(1-x_2)^{-1}=\frac{(1-x_2)^{-1}}{w^{\frac{1}{n}}_0(x)}=u_{10}(x),\ x\in \Omega_2,
\end{equation}
and the Dirichlet boundary value condition
\begin{equation}\label{eq18.11}
u(x,t)=g(x,t),\ (x,t)\in \Gamma,
\end{equation}
 where $0\leq g(x,t)\in C(\overline{Q}_T)$ and is compatible with the boundary value conditions (\ref{eq9.114})-(\ref{eq9.115}). By the classical parabolic equation theory \cite{LSU}, there is a classical solution $u_{1\varepsilon}(x,t)\in C^1(Q_T), \frac{\partial^2 u_{1\varepsilon}}{\partial x_2^2}\in C(\overline{Q}_T)$ to this problem. Moreover, by Proposition \ref{pro5.1}, when $t<T_1$, it is clearly that $u_{1\varepsilon}\rightarrow u$ in analytic sense.

If there is an interior point $(x,t_1)\in Q_T$ such that
$$
u_{\varepsilon}(x,t_1)= 0,
$$
 by the strong maximum value principle \cite[Theorem 1, Chapter 2]{F1}, we have
 $$
u_{\varepsilon}(x,t)= 0,\ \text{for any}\ t<t_1.
$$
 This is impossible by Proposition \ref{pro5.1}. Then we know that
 \begin{equation}\label{eq18.13}
0<c\leq u_{\varepsilon}(x,t)\leq C,\ (x,t)\in Q_T,
\end{equation}
where $c$ and $C$ are independent of $\varepsilon$.

By this fact, similar to the proof of that \cite[Theorem 3]{pa40}, we can prove the following

\begin{theorem}\label{thm6.1}
If the Ole\v{i}nik assumption is true, $0\leq g(x,t)\in C(\overline{Q}_T)$, then there is a global solution $u\in BV(Q_T)\bigcap L^{\infty}(Q_T)$ of equation (\ref{eq9.112}) with the initial-boundary value conditions (\ref{eq9.113})-(\ref{eq9.114}) in the sense of Definition \ref{def6.1}, and
\begin{equation}\label{eq18.15}
{u^{-\frac{1+n}{2}}}u_{x_2}\in L^2(Q_T).
\end{equation}
\end{theorem}

\section{The stability independent of boundary value conditions}

This section investigates the stability of Bounded Variation (BV) solutions for the dilatant MHD boundary layer Equation (\ref{eq1.3}), assuming the Ole\u{i}nik condition (\ref{eq9.100}) holds for the initial data $w_0$.

\subsection{Stability of entropy solutions for the new system (\ref{eq9.112})-(\ref{eq9.115})}

\begin{theorem}\label{thm5.1} Let $u$ and $v$ be two entropy solutions
of equation (\ref{eq9.112}) with the initial value conditions $u_{0}$ and $v_{0}$ respectively. Under the Ole\v{i}nik assumption (\ref{eq9.100}), the following stability estimate holds:
\begin{equation}\label{e70}
\int_{\Omega}\mid u(x,t)-v(x,t)\mid dx\leq c\int_{\Omega}\mid
u_{0}(x)-v_{0}(x)\mid dx.
\end{equation}
\end{theorem}

\begin{proof} If we denote that $u=u(x,t)$ and $v=v(y,\tau)$ respectively, then $u(x,t)$ satisfies entropy inequality (\ref{eq9.116}) and $v(y,\tau)$ satisfies the corresponding entropy inequality as following
\begin{equation}\label{eq7.1}
\begin{split}
&\iint\nolimits_{Q_{T}} \left\{I_{\zeta}(v-l)\varphi_{\tau}+[y_2U\varphi_{y_1}-A\varphi_{y_2}]I_{\zeta}(v-l)\right.
\\
&-(n-1)n\nu (1-y_2)^n\int_{l}^{v}s^{-(n+1)}S_{\zeta}(s-k)ds
\\
&\left.+n\nu (1-y_2)^{n+1}\int_l^{v}s^{-(n+1)}S_{\zeta}(s-l)ds\varphi_{y_{2}y_{2}}
-\frac{n\nu }{v^{n+1}}(1-y_2)^{n+1}v_{y_2}^2S'_{\zeta}(v-l)\varphi\right\}dyd\tau
\\
-&(n+1)\iint \nolimits_{Q_{T}}n\nu (1-y_2)^n\int_{l}^{v}s^{-(n+1)}S_{\zeta}(s-l)ds\varphi_{y_2}dyd\tau
\\
-&\iint \nolimits_{Q_{T}}\left(y_2U_{y_1}-A_{y_2}\right)vS_\zeta(v-l)\varphi dyd\tau
\\
-&\left(1-\frac{1}{n}\right)\iint \nolimits_{Q_{T}}n\nu (1-y_2)^{-n}\int_{l}^{v}s^{-n}S'_\zeta(s-l)ds\varphi dyd\tau
\\
+&\iint \nolimits_{Q_{T}}\left[y_2U_{y_1}-A_{y_2}+(1-y_2)^{-1}A-\frac{B_1}{n}\right]v S_{\zeta}(v-l)\varphi dyd\tau
\\
\geq &0.
\end{split}
\end{equation}
Here $\varphi\in C_{0}^{2}(Q_{T})$, $\varphi_{y_2y_2}\in C(\overline{Q}_T)$, $\varphi\geq 0$, and $l$ is any given number.

Similar as \cite{Z03}, in order to use Kruzkov's bi-variables method,  we define $\varphi=\psi (x,t,y,\tau)$ as
\begin{equation*}%\label{eq3.01}
\psi (x,t,y,\tau)=\phi (x,t)j_{h}(x-y,t-\tau),
\end{equation*}
where
\begin{equation*}
j_{h}(x-y,t-\tau)=\omega_{h}(t-\tau)\Pi_{i=1}^{N}\omega
_{h}(x_{i}-y_{i}).
\end{equation*}
 Then we can choose $k=v(y,\tau)$ in (\ref{eq9.116}) and let $l=u(x,t)$ in (\ref{eq7.1}), plus them together to obtain
\begin{equation*}%\label{eq7.2}
\begin{split}
&\iint_{Q_{T}}\iint_{Q_{T}}\bigg\{I_{\zeta}(u-v)(\psi_{t}+\psi_{\tau})
\\
&-(n-1)n\nu (1-x_2)^n\int_k^{u}s^{-(n+1)}S_{\zeta}(s-k)ds
\\
&-(n-1)n\nu (1-y_2)^n\int_{l}^{v}s^{-(n+1)}S_{\zeta}(s-k)ds
\\
&+\left[ n\nu (1-x_2)^{n+1}\int_{v}^{u}s^{-(n+1)}S_{\zeta}(s-v)ds\psi_{x_{2}x_{2}}\right.
-\frac{n\nu }{u^{n+1}}(1-x_2)^{n+1}u_{x_2}^2S'_{\zeta}(u-v)psi
\\
+& \left.n\nu (1-y_2)^{n+1}\int_{u}^{v}s^{-(n+1)}S_{\zeta}(s-u)ds\psi_{y_{2}y_{2}}
-\frac{n\nu }{v^{n+1}}(1-y_2)^{n+1}v_{y_2}^2S'_{\zeta}(v-u)\psi\right]\bigg\}dxdtdyd\tau
\\
&+[x_2U(x,t)\psi_{x_1}-A(x,t)\psi_{x_2}]I_{\zeta}(u-v)
+[y_2U(y,\tau)\psi_{y_1}-A(y,\tau)\psi_{y_2}]I_{\zeta}(v-u)
\\
&-\left(n\nu (1-x_2)^{n+1}u^{-(n+1)}u_{x_2}^2+n\nu (1-y)^{n+1}v^{-(n+1)}v_{y_2}^2\right)S'_{\zeta}(u-v)
\psi\bigg\}dxdtdyd\tau
\end{split}
\end{equation*}
\begin{equation}\label{eq7.2}
\begin{split}
&-(n+1)\iint_{Q_{T}}\iint_{Q_{T}}\left[n\nu (1-x_2)^n\int_{v}^{u}s^{-(n+1)}S_{\zeta}(s-v)ds\psi_{x_2}\right.
\\
&\left.+n\nu (1-y_2)^n\int_{u}^{v}s^{-(n+1)}S_{\zeta}(s-u)ds\varphi_{y_2}\right]dxdtdyd\tau
\\
&-\iint_{Q_{T}}\iint_{Q_{T}}\left[\left(x_2U_{x_1}-A_{x_2}\right)uS_\zeta(u-v)+\left(y_2U_{y_1}-A_{y_2}\right)vS_\zeta(v-u)\right]\psi
dxdtdyd\tau
\\
&-(n-1)\iint_{Q_{T}}\iint_{Q_{T}}\left[\left(n\nu (1-x_2)^{-(n+1)}u^{-n}S_\zeta(u-v)\right.\right.
\\
&+\left.\left.n\nu (1-y_2)^{-(n+1)}v^{-n}S_\zeta(v-u)\right)\right]\psi dxdtdyd\tau
\\
&-\left(1-\frac{1}{n}\right)\iint_{Q_{T}}\iint_{Q_{T}}\left[n\nu (1-x_2)^{-n}\int_{v}^{u}S^{-n}S'_{\zeta}(s-v)ds\right.
\\
&\left.+n\nu (1-y_2)^{-n}\int_{u}^{v}S^{-n}S'_{\zeta}(s-u)ds\right]\psi dxdtdyd\tau
\\
&+\iint_{Q_{T}}\iint_{Q_{T}}\left\{\left[x_2U_{x_1}-A_{x_2}+(1-x_2)^{-1}A-\frac{B_1}{n}\right]u S_{\zeta}(u-v)\right.
\\
+&\left.\left[y_2U_{y_1}-A_{y_2}+(1-y_2)^{-1}A-\frac{B_1}{n}\right]v S_{\zeta}(v-u)\right\}\psi dxdt dyd\tau
\\
\geq& 0.
\end{split}
\end{equation}

Letting $h\rightarrow 0$  and  $\zeta\rightarrow 0$ in (\ref{eq7.2}), we have
\begin{equation*}%\label{eq3.68}
\begin{split}
&\iint_{Q_{T}}\bigg\{|u(x,t)-v(x,t)|\phi_{t}+(x_2U\phi_{x_1}-A\phi_{x_2})|u(x,t)-v(x,t)|
\\
&+\left(1-\frac{1}{n}\right)n\nu (1-x_2)^n\frac{|u^n-v^n|}{u^nv^n}\phi_{x_2}
\\
&+n^2\nu (1-x_2)^{n+1}\frac{|u^{n}(x,t)-v^{n}(x,t)|}{u^n(x,t)v^n(x,t)}\phi_{x_2x_2}
-\frac{2(n+1)}{n}(1-x_2)^nn\nu \frac{|u^{n}(x,t)-v^{n}(x,t)|}{u^n(x,t)v^n(x,t)}\phi_{x_2}
\\
&+(x_2U_{x_1}-A_{x_2})|u(x,t)-v(x,t)|\phi\\
&+\left[x_2U_{x_1}-A_{x_2}+(1-x_2)^{-1}A-\frac{B_1}{n}\right]|u(x,t)-v(x,t)|\phi
\\
&-(n-1)(1-x_2)^{n-1}n\nu \frac{|u^{n}(x,t)-v^{n}(x,t)|}{u^n(x,t)v^n(x,t)}\phi
\bigg\}dxdt
\\
\geq& 0.
\end{split}
\end{equation*}
The above inequality can be simplified to

\begin{equation}\label{eq7.3}
\begin{split}
&\iint_{Q_{T}}\bigg\{|u(x,t)-v(x,t)|\phi_{t}+(x_2U\phi_{x_1}-A\phi_{x_2})|u(x,t)-v(x,t)|
\\
&+n^2\nu (1-x_2)^{n+1}\frac{|u^{n}(x,t)-v^{n}(x,t)|}{u^n(x,t)v^n(x,t)}\phi_{x_2x_2}
-\frac{2(n+1)}{n}(1-x_2)^nn\nu \frac{|u^{n}(x,t)-v^{n}(x,t)|}{u^n(x,t)v^n(x,t)}\phi_{x_2}
\\
&+(x_2U_{x_1}-A_{x_2})|u(x,t)-v(x,t)|\phi\\
&+\left[x_2U_{x_1}-A_{x_2}+(1-x_2)^{-1}A-\frac{B_1}{n}\right]|u(x,t)-v(x,t)|\phi
\\
&-(n-1)(1-x_2)^{n-1}n\nu \frac{|u^{n}(x,t)-v^{n}(x,t)|}{u^n(x,t)v^n(x,t)}\phi
\bigg\}dxdt
\\
\geq& 0.
\end{split}
\end{equation}

The unusual lies in that (different from those in \cite{Z03}): we choose the test function $\rho(x)=x_1^2(X-x)^2x_2^3(1-x_2)^3$ and define
$$
\varphi_{\lambda}(x)=\left\{\begin{array}{cc}
\sin\frac{\rho(x)}{\lambda},\ \ &\ \ {\rm if}\ \ 0\leq \rho(x)< \frac{\pi\lambda}{2},\\
1,\ \ &\ \ {\rm if}\ \rho(x)\geq \frac{\pi\lambda}{2},
\end{array}
\right.
$$
 where $\lambda$ is small enough.

Now, we can choose the test function $\phi$ in (\ref{eq7.3}) as
\begin{equation*}
\phi(x,t)=\eta(t)\varphi_{\lambda}(x),
\end{equation*}
where $0\leq\eta(t)\in C_0^{1}(t)$. Then
\begin{eqnarray*}
&&\partial_{x_{i}}\phi(x,t)=\eta(t)\partial_{x_{i}}\varphi_{\lambda}(x)
\nonumber\\
 &=&\eta(t)\frac{1}{\lambda}\cos\frac{\rho(x)}{\lambda}\rho_{x_i}(x).
\end{eqnarray*}
If $0\leq \rho(x)< \frac{\pi\lambda}{2}$,
\begin{eqnarray*}
&&\phi_{x_ix_j}(x,t)=\frac{1}{\lambda}\eta(t)
\left[-\frac{1}{\lambda}\sin\frac{\rho(x)}{\lambda}\rho_{x_{i}}\rho_{x_{j}}+\cos\frac{\rho(x)}{\lambda}\rho_{x_ix_j}(x)\right]
\nonumber\\
 &=&-\frac{1}{\lambda^{2}}\eta(t)
\sin\frac{\rho(x)}{\lambda}\rho_{x_{i}}\rho_{x_{j}}+\frac{1}{\lambda}\eta(t)\cos\frac{\rho(x)}{\lambda}\rho_{x_ix_j}(x).
\end{eqnarray*}
If $\rho(x)\geq\frac{\pi\lambda}{2}$, then
$$
\phi_{x_i}=0,\ \phi_{x_ix_j}(x,t)=0,\  i,j=1,2,\cdots, N.
$$
The inequality (\ref{eq7.3}) now changes to
\begin{equation}\label{eq7.4}
\begin{split}
&\iint_{Q_{T}}\bigg\{|u(x,t)-v(x,t)|\eta'(t)\psi_{\lambda}+\eta(t)\frac{1}{\lambda}\cos\frac{\rho(x)}{\lambda}(x_2U\rho_{x_1}-A\rho_{x_2})|u(x,t)-v(x,t)|
\\
&+n^2\nu (1-x_2)^{n+1}\frac{|u^{n}(x,t)-v^{n}(x,t)|}{u^n(x,t)v^n(x,t)}\left[-\frac{1}{\lambda^2}\sin\frac{\rho}{\lambda}\rho_{x_2}^2
+\frac{1}{\lambda}\cos\frac{\rho}{\lambda}\rho_{x_2x_2}\right]\eta(t)
\\
&-2(n-1)\nu(1-x_2)^n \frac{|u^{n}(x,t)-v^{n}(x,t)|}{u^n(x,t)v^n(x,t)}\frac{1}{\lambda}\cos\frac{\rho}{\lambda}\rho_{x_2}
\\
&+\left[2(x_2U_{x_1}-A_{x_2})+(1-x_2)^{-1}A-\frac{B_1}{n}\right]|u(x,t)-v(x,t)|
\\
&\left.-n(n-1)\nu(1-x_2)^{n-1}\frac{|u^{n}(x,t)-v^{n}(x,t)|}{u^n(x,t)v^n(x,t)}\eta(t)\psi_{\lambda}\right]\bigg\}dxdt
\\
\geq& 0.
\end{split}
\end{equation}

Since $\Omega_2=\{(x_1,x_2): 0<x<X, \ 0<x_2<1\}$, we have
$$
\rho_{x_1}=\rho_{x_2}=\rho_{x_2x_2}=0, \ x=(x_1,x_2)\in \partial\Omega_2.
$$
If we let $\lambda\rightarrow 0$ in (\ref{eq7.3}), then we can deduce that
\begin{equation}\label{eq7.13}
\begin{split}
&\iint_{Q_{T}}\bigg\{\mid u(x,t)-v(x,t)\mid  \eta'(t)
\\
&+\left[2(x_2U_{x_1}-A_{x_2})-\frac{B_1}{n}+\frac{2A(1-x_2)^{-1}}{n+1}+c_1\right]|u(x,t)-v(x,t)|\eta(t)\bigg\}dxdt
\\
 \geq& 0.
\end{split}
\end{equation}
For $0<\tau<s<T$, we choose
$$
\eta (t)=\int_{\tau-t}^{s-t}\omega_{\epsilon}(\sigma)d\sigma,\ \ \
\epsilon <\min \{\tau, T-s\},
$$
where $\omega_{\epsilon}(t)$ is the kernel of mollifier with $
\omega_{\epsilon }(t)=0$ for $t\notin (-\epsilon,\epsilon)$.
Letting $\varepsilon\rightarrow 0$ in (\ref{eq7.13}), we have
\begin{equation}\label{eq7.14}
\int_{\Omega}|u(x,s)-v(x,s)|dx\leq\int_{\Omega}|u(x,\tau)-v(x,\tau)|dx+c\int_{\tau}^{s}\int_{\Omega}|u(x,t)-v(x,t)|dxdt.
\end{equation}
Consequently, by Gronwall's inequality, the desired result follows by letting $\tau \rightarrow 0$.
\end{proof}

 This theorem shows that, since equation (\ref{eq9.112}) is an ultra-parabolic equation, even without any boundary value condition, the stability of BV solutions is true only if the initial value condition (\ref{eq9.113}) is imposed.

\subsection{Stability of Bounded Variation (BV) solutions for the dilatant MHD boundary layer equation}

Come back to the dilatant MHD boundary layer equation \ref{eq1.3}, from Theorem \ref{thm5.1}, we have

\begin{corollary}\label{cor5.2} Let $w_1$ and $w_2$ be two BV solutions
of Equation (\ref{eq1.3}) with the initial value conditions $w_{10}$ and $w_{20}$ respectively, but without any boundary value condition. Under the Ole\v{i}nik assumption (\ref{eq9.100}), the following stability estimate holds:
\begin{equation}\label{e71}
\int_{\Omega_2}\left|w_1(\xi,\eta,\tau)^{-\frac{1}{n}}-w_2(\xi,\eta,\tau)^{-\frac{1}{n}}\right| (1-\eta)d\xi d\eta
\leq c\int_{\Omega_2}\left| w_{10}^{-\frac{1}{n}}-w_{20}^{-\frac{1}{n}}\right|(1-\eta)d\xi d\eta.
\end{equation}
\end{corollary}

As a conclusion, since the entropy solutions defined in our paper are in $BV(Q_T)\bigcap L^{\infty}(Q_T)$, by that $w=u^n(1-x_2)^{-n}$ and $n>1$,  we know that
\begin{equation}\label{e72}
w_{\xi}\in BV(Q_T)\bigcap L^{\infty}(Q_T),\ w_{\eta}\in BV_{loc}(Q_T)\bigcap L_{loc}^{\infty}(Q_T).
\end{equation}
 For any small enough $\delta>0$, if we denote
$$
\Omega_{2\delta}=\{0<\xi<X,\ 0<\eta<1-\delta\}
$$
and $Q_{T\delta}=\Omega_{2\delta}\times (0,T)$, then from (\ref{e72}), we have
\begin{equation*}%\label{e73}
w_{\xi}\in BV(Q_{T\delta}),\ w_{\eta}\in BV(Q_{T\delta}),
\end{equation*}
from the dilatant non-Newtonian boundary layer Equation (\ref{eq1.3}) itself,
one knows that $n\nu w^{\frac{1+n}{n}}w_{\eta\eta}$ is a bounded measure in $Q_{T\delta}$. Then the nonlinear boundary value conditions (\ref{eq1.41}) are the compatibility conditions.
Accordingly, the dilatant non-Newtonian boundary layer Equation (\ref{eq1.3}) with the  nonlinear boundary value condition (\ref{eq1.4})-(\ref{eq1.41}) is well-posed, and only if all assumptions in Theorem \ref{thm2.5} are given, by the inverse transformation of the Crocco transformation, we know the non-Newtonian fluids boundary layer system (\ref{eq1.1})-(\ref{eq1.2}) is well-posedness.

\section{Spatiotemporal regularity}

As previously mentioned, the dilatant MHD boundary layer Equation (\ref{eq1.3}) is not inherently a parabolic equation in the divergent form of (\ref{eq1.91}). By setting the innovative transformation $u=w^{-\frac{1}{n}}(1-x_2)$, the dilatant MHD boundary layer equation  (\ref{eq1.3}) can be transformed into an ultra-parabolic equation in the divergent form of (\ref{eq9.112}). Generally, the BV analysis methods employed in \cite{Z01,Z02,pa40,zf1} rely on the usual Dirichlet boundary value condition, but the boundary value condition (\ref{eq9.114}) is with a nonlinear form, the methods in \cite{Z01,Z02,pa40,zf1} can not be adopted verbatim. Fortunately, the spatial domain considered in this paper $\Omega_2$ is just a rectangle, then we can choose a smooth test function depending on $\Omega_2$ itself to study the stability of BV solution matching up with the dilatant MHD boundary layer equation  (\ref{eq1.3}). By the Crocco inverse transformation, we know that the original the dilatant MHD boundary layer equation  (\ref{eq1.1})-(\ref{eq1.2})is well-posedness.

\subsection{The geometry of $\Gamma_u$}
We can discuss of the geometry of $\Gamma_u$ in which $u$ is a BV solution of Equation (\ref{eq9.112}). Comparing Equation (\ref{eq9.112}) with the ultra-parabolic Equation (\ref{eq1.91}), we know
$$
a(u,x,t)=n\nu\frac{(1-x_2)^{n+1}}{u^{n+1}}.
$$
Thus, in the discontinuous point, $u^{+}>u^{-}$, we know
\begin{equation}\label{e6.1}
A(u,x,t)=\int_{0}^u a(s,x,t)ds>0, \ x_2<1
\end{equation}
due to (\ref{eq18.13}). By Theorem \ref{t3.10} and Corollary \ref{c3.11}, for every given $t\in [0,T)$, if $1$-dimensional
Hausdorff measure of $\Gamma_{2}^{t}$, $H(\Gamma_{2}^{t})\neq0$, then (\ref{e6.1}) implies that
$$
v_2^{t}=0.
$$
This fact means that the jump points of $u$, for every given $t\in
[0,T)$, $\Gamma_{2}^{t}$ is parallel to the $x-$ axis.

Recalling that the dilatant MHD boundary layer equation  (\ref{eq1.3}) $w=u^{-n}(1-x_2)^n$ and $u$ is strictly positive in $Q_T$, we have the same conclusion: the jump points of $w$, for every given $t\in[0,T)$, $\Gamma_{2}^{t}$ is parallel to the $x-$ axis.

\subsection{Discussion on spatiotemporal regularity}

We first notice that Theorem \ref{t3.10} and Corollary \ref{c3.11} can be generalized to the BV solution of the following equation
\begin{equation}\label{eq6.2}
\frac{\partial u}{\partial t}=\frac{\partial}{\partial x_{2}}\left(a(u,x,t)\frac{\partial u}{\partial x_{2}}\right)+f_i(x)D_iu+c(u,x,t)+g(x,t),\ \ (x,t)\in Q_{T}= \Omega_1\times (0,T),
\end{equation}
only if $g(x,t)\in L^1(Q_T)$. Obviously, Equation (\ref{eq6.2}) is also an ultra-parabolic equation which is just a minor version of Equation (\ref{eq1.91}).

Thus, if we make the partial derivative  $\frac{\partial }{\partial t}$ on Equation (\ref{eq9.112}) and let $u_1=u_t$, then we obtain
\begin{equation}\label{eq6.3}
\begin{split}
&u_{1t}=\frac{\partial}{\partial x_2}\left(\frac{n\nu (1-x_2)^{n+1}}{u^{n+1}}u_{1x_2}\right)-\frac{\partial}{\partial x_1}(x_2Uu_1)
\\
&+\left(1-\frac{1}{n}\right)n\nu \frac{\partial}{\partial x_2}[(1-x_2)^nu_1^{-n}]+\frac{\partial}{\partial x_2}(Au_1)-n\nu(1-x_2)^{n+1}\frac{\partial}{\partial x_2}\left(\frac{n+1}{u^{n+2}}v\right)
\\
&+\left[x_2U_{x_1}-Ax_2+(1-x_2)^{-1}A-\frac{B_1}{n}\right]u_1
\\
&+u\frac{\partial}{\partial t}\left[x_2U_{x_1}-Ax_2+(1-x_2)^{-1}A-\frac{B_1}{n}\right]-\frac{\partial}{\partial x_1}(x_2U_tu)+\frac{\partial}{\partial x_2}(A_tu).
\end{split}
\end{equation}
This equation is a special case of ultra-parabolic equation (\ref{eq6.2}), accordingly, one can study its BV solution and employ Theorem \ref{t3.10} and Corollary \ref{c3.11} to study the geometry of $\Gamma_{u_1}$ which is the set of all jump points of $u_1$.

Similarly, we can make the partial derivative  $\frac{\partial}{\partial x_1}$ on Equation (\ref{eq9.112}) and obtain a similar ultra-parabolic equations as Equation (\ref{eq6.3}) to study the BV solution and the geometry of the jump points of $u_{x_1}$. Certainly, since there is variable $x_2$ in the two-order partial derivative term $\frac{\partial}{\partial x_2}\left(\frac{n\nu (1-x_2)^{n+1}}{u^{n+1}}u_{x_2}\right)$ in Equation (\ref{eq9.112}), by making the partial derivative $\frac{\partial}{\partial x_2}$ on  Equation (\ref{eq9.112}) to show that the obtained equation on the unknown variable $u_{x_2}$ have a BV solution seems more complicate, no to mention making $\frac{\partial^2 }{\partial x_2^2}$ on Equation (\ref{eq9.112}).

 \subsection{BV analytic method for the regularity}

 As introduced at the beginning of this paper, the boundary layer theory, as the asymptotic equation of the Navier-Stokes equations, presents a challenging and formidable task in studying its regularity or even proving the existence of smooth global classical solutions under the Ole\v{i}nik assumption. This paper employs BV analysis to reveal the geometric properties of the discontinuity set of solutions for the dilatant MHD boundary layer equation, undoubtedly providing new perspectives for research in this field.
Regrettably, it is well known that while the first-order generalized partial derivatives of BV solutions are functions of bounded variation, this does not guarantee the continuity of the original function itself. Functions of bounded variation may have discontinuity points, with non-continuous monotonic functions being a typical example. Therefore, even if the partial derivatives satisfy the bounded variation condition, the original function may still be discontinuous at certain points. Unless it can be proven that all the partial derivatives of $u$, which is a BV solution of the dilatant MHD boundary layer equation (\ref{eq9.112}), are bounded, then $\Gamma_u$ is empty and so $u$ is a continuous function. The essential difficulty lies in that it lacks an effective method to prove that the weak solution of the ultra-parabolic equation Equation (\ref{eq6.2}) has bounded partial derivatives.

In summary, with the landmark breakthrough that OpenAI has declared that the regularity problem of solutions to the 3D Navier-Stokes equations-one of the famous Millennium Prize Problems-was resolved (Of course, this still awaits rigorous verification by mathematicians), it is foreseeable that a series of closely related open problems, including the smoothness issue for the 3D incompressible Euler equations and the regularity problem for the 2D incompressible non-Newtonian flow boundary layer equations, will attract rapidly growing attention and in-depth research efforts from the mathematical community.
This work not only proved the existence of global solutions for the dilatant MHD boundary layer,but also presents a new perspective for studying the regularity of solutions to dilatant magnetohydrodynamic (MHD) boundary layer equation (\ref{eq1.3}), this also indirectly provides valuable support for the regularity problem of dilatant magnetohydrodynamic (MHD) boundary layer system (\ref{eq1.1})-(\ref{eq1.2}).

\section*{Competing interests}
The author declares that he has no competing interests.

\section*{Data Availability Statement}
  No data were used to support this study.

\section*{Funding} The paper is supported by Natural Science
Foundation of Fujian Province (No. 2022J011242), China.

\end{document}